\documentclass{article}
\usepackage[letterpaper, margin=1in]{geometry}
\usepackage{amsthm, amsmath, amssymb}
\usepackage{mathtools}
\usepackage{mleftright}
\usepackage{comment}
\usepackage{setspace}
\usepackage{multirow}
\usepackage{enumitem}
\usepackage{xcolor}
\usepackage[utf8]{inputenc}
\usepackage{natbib}
\usepackage{titlesec}
\usepackage{url} 
\usepackage{comment} 
\usepackage{natbib}
\usepackage{xr-hyper}
\usepackage[colorlinks=true,allcolors=blue]{hyperref}
\usepackage{graphicx} 
\usepackage{bbm}
\usepackage{bbold}
\usepackage{pifont}
\usepackage{amssymb}
\usepackage{mathbbol}
\usepackage{float}
\usepackage{algpseudocode}
\usepackage{algorithm}
\usepackage{float}
\definecolor{burntorange}{RGB}{204, 85, 0}
\usepackage[normalem]{ulem}
\usepackage{tabularray}
\usepackage{bm} 
\usepackage{setspace}
\usepackage{multirow}
\usepackage{lscape}
\usepackage{rotating}
\usepackage{adjustbox}
\usepackage{arydshln}
\usepackage{booktabs}
\usepackage{ragged2e}
\usepackage{tikz}
\usepackage{caption}
\usepackage{subcaption}
\usepackage[title]{appendix}

\usepackage{xparse}
\usepackage[affil-it]{authblk}

\usepackage{float}
\def\*#1{\mathbf{#1}}
\def\^#1{\mathbf{#1}}
\def\##1{\mathbb{#1}}

\DeclareSymbolFontAlphabet{\amsmathbb}{AMSb}%

\definecolor{blue}{RGB}{0,0,255}
\definecolor{slightgreen}{RGB}{34,139,34}
\definecolor{skyblue}{RGB}{30,180,255}
\definecolor{plum}{rgb}{0.56, 0.27, 0.52}

\def\B{\bm{B}} \def\b{\bm{b}}

\def\R{\bm{R}}

\def\T{\bm{T}}

 \def\x{\bm{x}}

\NewDocumentCommand{\evalat}{sO{\bigg}mm}{%
  \IfBooleanTF{#1}
   {\mleft. #3 \mright |_{#4}}
   {#3#2|_{#4}}%
}

\def\1{\bm{1}}

\usepackage{atbegshi}

\makeatletter
\newcommand*{\addFileDependency}[1]{%
    \typeout{(#1)}%
    \@addtofilelist{#1}%
    \IfFileExists{#1}{}{\typeout{No file #1.}}%
}
\makeatother

\title{Graph-based Game Evaluation Framework in Auto Battler Games with Applications}
\author[1]{Jake Yizhou Cai \thanks{Corresponding Author: yizhouc@txstate.edu}}
\author[1]{William Jiahong Sun \thanks{kni32@txstate.edu}}

\affil[1]{Department of Mathematics, Texas State University}

\definecolor{RevisionRed}{HTML}{B00000}

\DeclareCaptionFont{revcolor}{\color{RevisionRed}}
\titlespacing*{\paragraph}{0pt}{0pt}{0.5em}

\begin{document}
\maketitle

\linespread{1.5}
\begin{abstract}
While sports management and esports are greatly transformed and shaped by statistical modeling , existing esports analytics focuses heavily on MOBA player-level ratings, win prediction, and also tactics, leaving auto battlers and deckbuilders without rigorous mathematical modeling or systematic balance evaluation. In this paper, we develop a statistically optimized system balance framework for auto battlers grounded in high-dimensional graph theory. By making unit--trait systems mathematically abstract into bipartite and local-optimum lineup graphs and using dynamic programming to calculate exact expected unit acquisition costs, the framework characterizes lineup growth curves and introduces structural balance metrics. To address missing match data for new designs, statistical learning is used to get generalizable system-level features for cross-release transfer. We empirically applied \emph{Teamfight Tactics} data and linked graph-based balance metrics to community ratings, finding that near-optimal opening share at matched budgets does not significantly refine reception. Instead, lineup flexibility and strategic openness significantly correlate with player ratings, which prefer clear, concentrated endgame archetypes with flexible transitions over numerically equalized yet rigid but fragmented systems.

\end{abstract}

\section{Introduction}
Statistics and data science have transformed the management paradigm of traditional professional sports over the past two decades. From sabermetrics in baseball to Expected Possession Value (EPV) and competitive balance theory in basketball and football, quantitative analysis not only supports team-level player valuation and in-game tactical decision-making, but also serves as a foundational basis for league administrators when designing draft rules, salary caps, and scheduling structures to sustain spectator appeal and long-term commercial value~\citep{szymanski2003,fry2012,cervone2016,albert2017}. The rapid expansion of the esports industry has introduced this data-driven analytical paradigm into digital competition. Benefiting from lossless server-side logging of frame-by-frame game states, economic flows, and interactive events, esports analytics even surpasses traditional sports in data granularity and sample scale~\citep{maymin2021}.

However, two pronounced structural imbalances are revealed by a review of the existing esports analytics literature. First, research attention is heavily skewed toward the multiplayer online battle arena (MOBA) genre (such as \emph{Dota 2} and \emph{League of Legends}), focusing on ladder skill rating, draft-stage win prediction, teamfight event detection, and real-time broadcast assistance~\citep{herbrich2006,schubert2016,hodge2021,ringer2023}. Collectible card games (CCGs) and auto battlers, which likewise command massive player bases and rely heavily on stochasticity and combinatorial optimization, have by contrast, received very limited scholarly investigation. Second, in terms of analytical perspective, the handful of existing studies on card games and auto battlers remain at the level of player-centric decision optimization or post-hoc prediction, such as training reinforcement learning agents to play cards automatically, optimizing fixed decklists, or predicting final match placement from end-of-game board snapshots~\citep{casian2020,hoover2020,phommee2026}. Such studies rarely dissect the underlying mathematical structure of the auto battler genre, and seldom adopt the perspective of game company and system designers to evaluate the balance quality of a numerical system. Neither, they didn't trace how structural design indicators propagate to macro-level player behavior and community evaluation, but to treat game rules as fixed exogenous constraints.

For auto battler designers, the essence of system balance goes far beyond simple principles common in traditional numerical design, such as making endgame win rates across compositions approximately equal. In an auto battler match, while combat itself is resolved automatically by the system, players make sequential stochastic decisions around shared shop odds and finite gold budgets. These decisions include buying units, leveling up population capacity, refreshing the shop, merging copies into higher star tiers, and activating trait bonuses. Consider a classic design dilemma: to unlock its top reward, a high-tier trait requires assembling six units, and the designer wants to preserve the sense of accomplishment of completing a capped composition while preventing players from assembling it too early and disrupting match ecology. At this juncture, the designer faces two fundamentally different interventions: nerfing the combat stats of the six-unit trait bonus, or increasing the shop cost of one key carry unit. After the composition is completed, the static power ceiling is altered by the former, whereas the expected economic cost and timing window required to assemble it are altered by the latter. Designers without unified mathematical analytical tools are left unable to answer two critical questions when relying solely on endgame win-rate statistics or limited manual play testing: how many opening paths can remain competitive with the front-running lineups at every level of cumulative gold expenditure? And when random shop offerings force a player to abandon their original plan, does the system preserve sufficient pivoting space and transitional pathways?

More significantly, a profound divergence often exists between designers' numerical intuition and players' macro-level experience. What both our synthetic simulations and empirical analyses confirm is this counterintuitive phenomenon: seemingly universal mechanical buffs can disproportionately amplify the advantage of front-running openings, turning ``raising overall strength'' and ``narrowing gaps across openings'' into conflicting design objectives. Similarly, when examining community ratings of official \emph{Teamfight Tactics} sets, the highest-rated set, S6 (9.70), and the lowest-rated set, S10 (3.09), differ by 6.61 points. Yet under the traditional static balance metric of ``late-stage near-optimal opening share at matched budgets,'' the poorly received S10 substantially outperforms S6. Beyond a narrow notion of win-rate parity, we are compelled by this empirical paradox to re-examine the true structural drivers of player evaluation at the system level.

To this end, this paper establishes a complete designer-oriented evaluation framework spanning underlying mathematical abstraction, stochastic cost modeling, cross-release utility inversion, and macro-level community feedback validation. Specifically, trait synergies and lineup substitutions in auto battlers are first formalized by us as a unit--trait bipartite graph and a fixed-population lineup neighborhood graph, which reveals how locally optimal plateaus and optimality gaps constrain players' unit-swapping decisions. We then employ dynamic programming to solve exactly for the minimum expected gold expenditure of multi-target shop rolling and leveling, construct growth curves for different openings along a common cumulative budget axis, and systematically define system balance metrics across multiple dimensions. To estimate model-implied parameters from generalizable unit attributes and active-trait features, real match data from \emph{Teamfight Tactics} are used in the empirical study, and for cross-set structural comparison and statistical linkage with community player ratings, these parameters are then transferred zero-shot to the static numerical configuration tables of 25 historical official releases.

This paper makes three primary contributions relative to existing literature. Prior work on auto battlers evaluates only static endgame strength while ignoring dynamic acquisition costs and path lock-in. To overcome this fundamental limitation at the level of mathematical mechanisms, this paper is the first to unify combinatorial trait topology and the stochastic shop-rolling economy within a joint framework of graph theory, dynamic programming, and information theory. At the level of methodology and engineering deployment, it proposes an interpretable cross-set valuation and balance auditing procedure that operates without requiring match data from a new release, enabling game design teams to quantitatively preview set ecology, identify key transitional units, and evaluate marginal effects of mechanical changes when only static numerical tables exist. Across a large cross-set sample we establish a statistical link between underlying system structural metrics and community reception, confirming that player evaluations are not driven by mechanical late-game power parity but instead exhibit a significant preference for systems whose endgame archetypes are concise and well-defined and whose openings are decoupled from endgame destinations. Finally, utilizing the constructed metrics, we explain this macro-level player behavior, pointing to quantifiable optimization targets for long-term live operations and set iteration.

\section{Literature Review}
Following the progressive trajectory of this study, this section systematically reviews four interrelated streams of literature and clarifies our theoretical positioning. This trajectory runs from transferring sports analytics paradigms, to identifying mechanistic gaps in auto battlers, to designer-oriented balance evaluation, and finally to macro-level player feedback.

\subsection{Statistical Modeling in Sports Management}

Embedding statistics and operations research into competitive rules and league management originated in traditional professional sports analytics. \cite{fry2012} systematically reviewed the trajectory of operations research and data analytics in professional sports, noting that quantitative methods have evolved from early descriptive box scores into a comprehensive discipline covering player valuation, tactical decision optimization, schedule design, and commercial operations. \cite{albert2017} further compiled modern statistical modeling methods across baseball, basketball, ice hockey, and football, illustrating how generalized linear models, hierarchical Bayesian inference, and spatial tracking data convert vague experiential judgments into precise probabilistic estimates.

Not any single algorithm, but rather its dual-perspective paradigm of evaluation and decision-making, is what esports analytics should borrow most from traditional sports analytics. Looking beyond coarse outcome metrics and quantifying dynamic process value is what statistical modeling strives to do, from the competitor and team perspective. For example, \cite{cervone2016} built a multiresolution stochastic process model on high-frequency NBA player-tracking data and proposed Expected Possession Value (EPV), achieving continuous valuation of the marginal contribution of every instantaneous decision during play. From the league administrator and rule-designer perspective, sports economics and management have long centered on competitive balance. The fundamental goal of tournament organizers, as pointed out by \cite{szymanski2003} in a classic survey on the economic design of sporting contests, is not for the outcome of every match to be made purely random, but for outcome uncertainty and competitive intensity to be sustained through rule design (such as prize structures, draft mechanisms, and regulatory constraints) so as to maximize long-term spectator engagement and consumption utility. Every numerical patch or mechanical addition in esports essentially restructures the incentive architecture and competitive balance of the entire competitive ecosystem. Game publishers and design teams thus play the role of ``super-league administrators.'' This insight establishes a critical theoretical analogy for our work.

\subsection{Esports Analytics and MOBA-Centric Bias}

With the professionalization of global esports tournaments and the opening of game telemetry APIs, the data science paradigm of traditional sports has migrated really quick into esports. As emphasized by \cite{maymin2021}, sample sizes orders of magnitude larger than traditional sports alongside lossless high-frequency data are naturally provided by esports, allowing sports statistical methods not only to be absorbed but also methodological innovation in competitive analytics to be driven. For instance, such innovation is driven by real-time win-probability models for \emph{League of Legends} being constructed to distinguish ``smart kills'' that raise team win probability from ``worthless deaths,'' with process-value assessment pushed to a new level. With the vast majority of work centered on MOBA titles such as \emph{Dota 2} and \emph{League of Legends}, strong genre concentration and application skew are exhibited by scholarly attention across more than a decade of quantitative esports research.

First, player skill rating and team matchmaking. The TrueSkill system proposed by \cite{herbrich2006} uses Bayesian factor graphs to dynamically update the mean and uncertainty of player skill from free-for-all or team match rankings, laying the foundation for modern esports ranking and matchmaking algorithms. Building on this, \cite{sapienza2019} tracked pre- and post-match TrueSkill changes of \emph{Dota 2} players, modeled teammate collaboration as an interaction network, and applied autoencoders to predict chemistry among previously unpaired players for intelligent team recommendation.

Second, pre-match drafting and real-time outcome prediction. \cite{semenov2017} systematically compared logistic regression, gradient boosted trees, and factorization machines for predicting \emph{Dota 2} match outcomes from the hero draft phase. \cite{schubert2016} segmented \emph{Dota 2} matches into discrete ``encounters'' via spatial interaction detection to assess team stage performance and forecast win probabilities. \cite{hodge2021} further integrated professional and high-MMR real-time state features to achieve 85\% live broadcast win-prediction accuracy within the first five minutes of professional matches.

Third, spectating experience and broadcast production assistance. \cite{ringer2023} fed continuous hero time-series state data from \emph{Dota 2} matches into neural networks to predict several seconds in advance which hero was most likely to be killed, giving live broadcast observers a lead-time window for camera switching across multi-lane skirmishes.

These studies share a common feature: they rarely dissect the mathematical structure of the game system itself or evaluate the quality of its design, while treating hero statistics, map rules, and economic mechanics as fixed, given premises and focusing on how players can win, how platforms should match players, or how audiences can follow matches. Still, they have enriched the esports analytics toolkit.

\subsection{Mechanistic Gaps in Auto Battler Genres}

Compared with MOBAs, collectible card games (CCGs), deckbuilding games, and auto battlers possess a fundamentally different strategic core: combat execution is almost all automated or turn-based, and the central strategic space consists of combinatorial optimization and resource management under stochastic card draws. Using \emph{Hearthstone} as an example, \cite{hoover2020} highlighted that such games integrate imperfect information, high-dimensional combinatorial construction spaces, asymmetric card synergies, and strong stochasticity, constituting a formidable benchmark for game artificial intelligence. Nevertheless, the overall volume of academic research on card games and auto battlers remains far smaller than that on MOBAs, and exhibits two prominent methodological limitations.

First, existing studies lean heavily toward player-perspective endgame prediction or fixed-deck search while overlooking underlying combinatorial topology and sequential economic costs. In the auto battler domain, \cite{casian2020} compared one-hot binary encodings with word2vec embeddings for outcome prediction on \emph{Teamfight Tactics} endgame match records. \cite{phommee2026} trained machine learning classifiers on Set 13 endgame compositions, star levels, population, items, and nominal gold cost to predict top-four finishes. Inherently post-hoc regressions on final boards, such studies are not only unable to evaluate new units lacking historical match data prior to release, but also obscure the most essential dynamic process of auto battlers: expected rolling cost and tempo differences. Two endgame lineups with identical nominal unit purchase costs may differ by dozens or even hundreds of gold in actual expenditure during play due to pool odds and refresh counts. Comparing only static endgame combat win rates neither identifies which compositions dominate early- and mid-game economic milestones, nor disentangles the confounding effect of early win-streak on the win rates of expensive capped lineups.

Second, the few studies oriented toward balance optimization in card games and auto battlers remain confined to static combat simulation without formal modeling of the stochastic acquisition stage. In card games, \cite{mahlmann2012} used evolutionary algorithms to search card combinations in the deckbuilding game \emph{Dominion} to improve skill differentiation and lead-change frequency. \cite{fontaine2019} proposed the Sliding Boundaries MAP-Elites algorithm to explore high-performing, diverse deck behavior spaces in \emph{Hearthstone}. \cite{demesentiersilva2019} applied the multi-objective evolutionary algorithm NSGA-II under fixed participating decks to simultaneously drive deck win rates toward 50\% and minimize perturbations to single-card stats. In auto battlers, the most representative design-balance framework is LUDUS by \cite{budijono2022}, which directly simulates automated battles and employs genetic algorithms to tune unit health, attack damage, and special mechanics so as to reduce win-rate variance across cards. When players must spend gold to acquire cards, a genuinely sound balance assessment should, as its authors acknowledge, compare the lineup strengths different sides can construct after undergoing equivalent purchasing and refreshing processes. LUDUS, however, fixes lineup size at three cards and strips away stochastic shop drafting and economic management. Moreover, existing approaches rely on compute-intensive black-box evolutionary search, lacking mathematical dissection that uses graph theory to capture unit--trait combinatorial membership and Markov decision processes with dynamic programming~\citep{puterman1994} to resolve expected acquisition costs and local-optimum traps.

\subsection{System Balance Evaluation and Macro-Level Player Feedback}

From the standpoint of game company and system designers, the core concern is not merely how to compute optimal play, but rather what constitutes good system balance and how system structure affects player retention and reception. Using formal concept analysis across 14 authoritative game design texts, \cite{becker2020} showed that neither industry nor academia holds a single consensus definition of ``game balance''. Instead, the concept intertwines fairness, absence of strictly dominant strategies, meaningful strategic choices, risk--reward alignment, and perceived balance.

In designer-assisted evaluation tools, academia has developed two main approaches: player-free pre-evaluation and automated metagame balancing. \cite{nelson2011} pioneered the use of reachability analysis, state-space search, and simulated agents to inspect rule structures in the absence of real player data. \cite{jaffe2012} introduced the ``restricted play'' framework, banning specific cards or starting conditions for agents to quantitatively diagnose design flaws and first-player fairness. More recent work extends to high-dimensional strategic ecologies. \cite{hernandez2020} specified desired strategy dominance relations as directed graphs and inversely optimized game parameters so the simulated ecology matches the target graph, while \cite{pendurkar2023} proposed bi-level entropy mechanism design, measuring gameplay diversity via the Shannon entropy of strategy usage to tune equipment parameters. \cite{saravanan2024} explored predicting macro-level metagame shifts in competitive \emph{Pokémon} following character bans.

Although these tools enhance automated parameter tuning, two critical blind spots restrict their direct application to auto battler set management. First, fundamentally different match experiences are conflated by static diversity metrics: the two sets may exhibit identical marginal entropy over endgame composition frequencies, yet one may lock each opening into a single endgame trajectory whereas the other allows flexible mid-game pivoting based on shop draws, and the distinction cannot be made by metrics based solely on marginal entropy. Second, a pronounced gap separates algorithmically defined ``mathematical balance'' from community ``subjective evaluation.'' In platform operations, the EOMM framework of \cite{chen2017} demonstrated that matchmaking aimed strictly at 50\% win-rate fairness is not optimal for player retention. In empirical player-experience studies, \cite{pfau2024} juxtaposed survey responses from 680 \emph{Guild Wars 2} players against over 4 million combat logs and found that players care deeply about their preferred class having at least one viable endgame build, while placing very little importance on strict numerical DPS parity across all builds. Likewise, qualitative studies of card game players in \emph{Faeria}~\citep{adinolf2019} and high-ranked \emph{Teamfight Tactics} players~\citep{feig2023} both indicate that when facing randomness, players most value having meaningful decisions every turn and feeling agency in flexibly solving problems with the cards they are dealt.

In summary, existing literature has not yet closed the full loop connecting ``underlying mathematical modeling of auto battlers, a dynamic balance metric system, data-free cross-release valuation transfer, and macro-level community validation.'' Addressing this core gap from a designer's perspective, this paper reshapes the measurement of auto battler system balance through bipartite graphs, dynamic programming, and conditional information entropy, and empirically tests the true impact of system metrics on overall player evaluation across 25 historical releases and over 140,000 community ratings.

\section{Methodology}

\subsection{Graph-Theoretic Abstraction and Lineup Strength Modeling}

To dissect the underlying combinatorial mechanics of auto battlers, we begin with a simplified setting. Suppose the board population cap is three units, each unit carries two traits, and any trait activates its bonus once two units sharing that trait are fielded. If a player holds four units, how should they choose three to deploy for maximum strength?

\begin{figure}[H]
\centering
\includegraphics[width=\linewidth,height=.49\textheight,keepaspectratio]{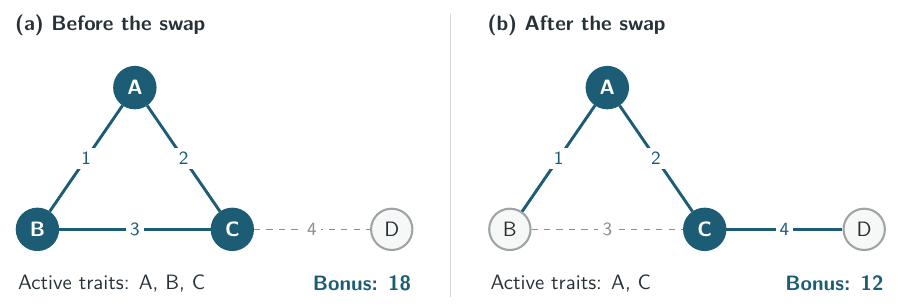}
\caption{A single substitution on the unit--trait multigraph. A deployed unit is an edge. Each trait with at least two incident deployed units contributes six points.}\label{fig:graphswap}
\end{figure}

This problem can be abstracted as an undirected topological graph. Each vertex represents a trait. If a unit possesses traits A and B, an edge is drawn between vertices A and B, with edge weight equal to the unit's individual value. When distinct units share the exact same pair of traits, parallel edges are introduced between the corresponding vertices, forming a multigraph. As illustrated in Figure~\ref{fig:graphswap}, units 1 through 4 correspond to edges AB, AC, BC, and CD, respectively. Deploying units 1, 2, and 3 yields degree 2 at vertices A, B, and C, activating all three traits. Replacing unit 3 with unit 4 leaves only A and C active, while B and D drop to degree 1 and deactivate. Assuming each active trait grants 6 points, this substitution forfeits 6 points of trait value, so overall lineup strength increases only if unit 4's individual value exceeds unit 3's by more than 6 points.

\begin{figure}[H]
\centering
\includegraphics[width=\linewidth,height=.49\textheight,keepaspectratio]{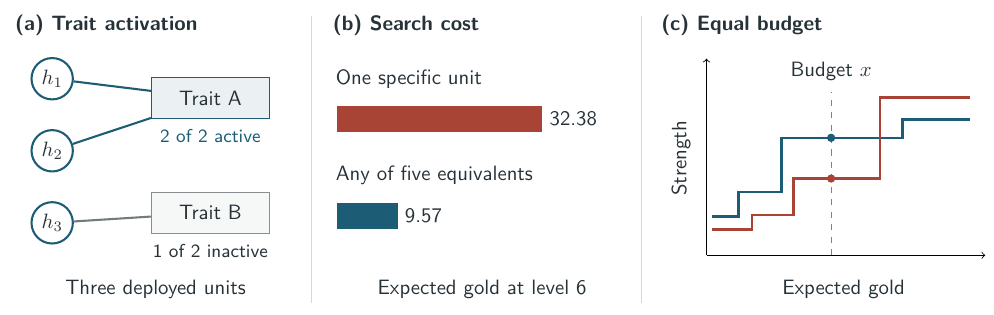}
\caption{From the trait graph to the budget comparison. A: unit membership and trait activation. B: expected gold to buy a three-cost unit at level six. C: two illustrative growth paths at a common budget.}\label{fig:mechanism}
\end{figure}

That lineup construction in auto battlers is fundamentally a combinatorial optimization problem on graphs is demonstrated by this example: $n$ edges are selected such that the degree of each trait vertex equals the number of deployed units possessing that trait, and total lineup strength equals the sum of selected edge weights plus the sum of bonuses across all activated vertices. In actual auto battlers, however, units usually possess three or more traits, which binary edges of an ordinary graph cannot represent. We therefore generalize naturally to a bipartite graph: the left vertex set represents units, the right vertex set represents traits, and edges connect each unit to its constituent traits. Any auto battler rule system is uniquely equivalent to a unit--trait bipartite graph, of which simple graphs and multigraphs are special cases, and any legal lineup is corresponded to by a subgraph thereof (see Panel~A of Figure~\ref{fig:mechanism}).

Once the graph representation is established, acquisition difficulty must also be characterized dynamically. Two openings can be considered: in one, only a single low-cost unit is needed to activate its core trait, whereas for a pivotal high-cost unit to be rolled, the other must wait for a higher-level shop. Throughout the early and mid game, the latter may be dominated by the former, even if identical endgame strength is achieved by both compositions. Acquisition costs and transitional paths must consequently be integrated into a unified framework, given that methods in which system quality is assessed solely from static endgame strength~\citep{casian2020,phommee2026} suffer from a fundamental limitation.

We encode the bipartite graph edges into a unit--trait incidence matrix $\B$, whose rows correspond to units $h$ and columns correspond to traits $t$:
\[
 B_{ht}=\begin{cases}1,&\text{if unit }h\text{ has trait }t,\\0,&\text{otherwise,}\end{cases}
 \qquad n_t(\b)=\sum_{h\in \b} B_{ht},
\]
where $\b$ denotes the currently deployed lineup and $n_t(\b)$ is the number of deployed units belonging to trait $t$. If unit $h$ occupies $a_h$ population slots (typically $a_h=1$. Special units such as Colossus and Dragons are detailed in Appendices~D and~E), the lineup must satisfy $\sum_{h\in \b}a_h\le p$ under population cap $p$. Let $s_h$ denote the star level of unit $h$, $u_h(s_h)$ its individual value at that star level, and $g_t(n)$ the bonus granted by trait $t$ when $n$ members are fielded. Total lineup strength is defined as:
\[
 S(\b)=\sum_{h\in \b}u_h(s_h)+\sum_t g_t\!\left(n_t(\b)\right),
\]
under the standard setting where at most one copy of each distinct unit is fielded. The marginal value of a single unit depends heavily on the current lineup state, because trait bonuses increase in discrete tiers (for example, 6 points at 2 units and 18 points at 4 units, meaning the 4th unit yields a net trait gain of 12 points whereas the 3rd unit yields 0 marginal trait gain). Figure~\ref{fig:mechanism} illustrates the full analytical pipeline from trait topology and expected purchase cost to matched-budget opening comparison.

\subsection{Local Optimality Structure and Opening Selection}

Under a fixed population cap, determining whether a lineup is structurally stable hinges on whether a single-unit swap can improve its strength. Accordingly, we construct the lineup graph: each vertex represents a legal lineup, and an undirected edge connects two lineups if they differ by exactly one unit (i.e., one can be transformed into the other via a single substitution), in which case they are termed neighbors.

If a maximal connected subset of lineups sharing identical strength can be mutually reached via sequences of single-unit swaps, we call this subset a plateau. If no single-unit substitution from any lineup on a plateau strictly increases strength, every lineup on that plateau is a local optimum. A lineup attaining the maximum strength $S^*$ among all legal lineups is a global optimum.

From the player’s decision-making perspective, a stronger practical constraint than global optimality is often imposed by local optimality. Bound by stochastic shop offerings and finite gold budgets, the strongest lineup is rarely assembled in one leap. Instead, local improvements from the current board state tend to be executed, which is why such settings are widely modeled by Markov decision processes~\citep{puterman1994}. When a player occupies a locally optimal lineup $\b$, escaping that plateau typically requires absorbing a short-term strength loss in exchange for a subsequent trait tier upgrade. We define the optimality gap as $S^*-S(\b)$: a small gap affords ample room for error, whereas a large gap suppresses willingness to pivot.

Based on this structure, we take the union of all lineups belonging to locally optimal plateaus together with the top-ranked lineups by initial strength to form the comparison set, capturing both ``locally trapped yet stable'' and ``inherently strong'' prototypical openings. When system scale causes combinatorial explosion, random sampling can be used for approximation. In our simulation and historical set analyses, we retain all locally optimal plateau members and the top ten lineups by strength as the baseline opening set.

\subsection{Dynamic Programming for Expected Acquisition Cost and Decision Paths}

Practically, player decisions weigh not only lineup strength but also the economic cost of stochastic rolling. A unit priced at 3 gold that requires an average of ten shop refreshes (at 2 gold each) to find incurs an actual expected cost of 23 gold. We therefore introduce expected acquisition cost to unify unit purchase expenditure, shop refresh, and leveling fees paid to unlock higher-cost odds or additional population slots.

An infinite unit pool is assumed and shared-pool contention across players is abstracted away to maintain analytical tractability. With an available board slot at a fixed shop level in the single-target case, the probability that the unit is displayed by at least one of the five independent slots is $q=1-(1-p)^5$, giving an expected refresh count of $1/q$, if the target unit is rolled with probability $p$ by a single shop slot.

Whether to remain at the current level and keep rolling or to level up first before rolling can be re-decided by the player in the general multi-target search setting after any subset of targets is acquired. Facing this large sequential decision space, prior studies have relied primarily on compute-intensive simulation~\citep{nelson2011,budijono2022,pendurkar2023}. Here, we employ dynamic programming (DP) working backward from the completed state to obtain exact solutions. Let $\R$ denote the multiset of still-missing units, $l$ the current shop level, $U_l$ the cost to level from $l$ to $l+1$, $P_l(\T)$ the probability that a single refresh at level $l$ yields the needed subset $\T$, and $c(\T)$ the total purchase price of $\T$. The minimum expected total expenditure $V(\R,l)$ to acquire and deploy the target from state $(\R,l)$ satisfies the Bellman equation:
\[
 V(\R,l)=\min\left\{U_l+V(\R,l+1),\
 \frac{2+\sum_{\T\ne\emptyset}P_l(\T)
 [c(\T)+V(\R\setminus \T,l)]}{1-P_l(\emptyset)}\right\}.
\]
On the right-hand side, the first term corresponds to leveling up before rolling, while the second, where an empty refresh costs 2 gold and returns to the same state, corresponds to staying at level $l$ and refreshing until at least one target unit appears. Three boundary conditions are naturally accommodated by this formulation: at maximum level, setting $U_l=\infty$ permits only refreshing. When the target probability at the current level is zero, leveling is mandatory. And once all units are acquired ($\R=\emptyset$) but population is below target size $m$, the terminal condition adds the remaining mandatory leveling cost $V(\emptyset,l)=\sum_{j=l}^{m-1}U_j$.

On this foundation, rational sequential evolution paths are characterized within a decision-theoretic framework~\citep{puterman1994}. The deployed lineup, unit star levels, shop level, and bench inventory are encapsulated by a state, while leveling, swapping, adding a unit, and upgrading a star level are comprised in actions. At each decision step, whether any legal deployment from the bench directly increases board strength is first checked by the agent, and if so the highest-gain bench move is executed. Otherwise, all candidate actions $a$ that strictly increase strength are enumerated, each action’s strength gain per unit cost is computed (strength increment $\Delta S(a \mid s)$ divided by minimum expected incremental expenditure $K(a \mid s)$ from the current state), and the action with the highest return per gold is greedily selected. If the top action is a star upgrade, the agent rolls exclusively for copies of that unit. If it is purchasing a new unit, the agent searches concurrently among the top three distinct candidate units ranked by return per gold. Chaining states and cumulative expenditures from the opening through the final step yields a growth path.

\subsection{Growth Curves and the System Balance Metric Framework}

To establish uniform, comparable balance metrics across openings and across game releases, we map growth paths onto a common cumulative gold axis to construct growth curves and 13 structural evaluation metrics spanning four dimensions.

\paragraph{Growth curve.}
Across repeated independent simulations of opening $i$, let $\bar C_{ik}$ and $\bar S_{ik}$ denote the mean cumulative cost and mean strength after the $k$-th action. At any given budget $x$, define the last affordable step as $k_i(x)=\max\{k:\bar C_{ik}\le x\}$. The growth curve of opening $i$ is then $F_i(x)=\bar S_{i,k_i(x)}$. This step function characterizes opening $i$'s expected combat strength at any cumulative gold investment level.

\paragraph{Near-optimal share and stage competitiveness.}
At budget $x$, an opening is considered near-optimal if its expected strength reaches at least $95\%$ of the maximum strength across all $m$ openings. The near-optimal share $Q(x)$ and the dominance share $D_i(x)$ of opening $i$ are defined as:
\begin{equation}
 Q(x)=m^{-1}\sum_{i=1}^{m} {\bf1}\!\left\{F_i(x)\ge0.95\max_j F_j(x)\right\},
 \label{NEAROPTIMALSHARE}
\end{equation}
\begin{equation}
 D_i(x)=(m-1)^{-1}\sum_{j\ne i}{\bf1}\!\left\{F_i(x)>1.05F_j(x)\right\}.
 \label{DOMINANCESHARE}
\end{equation}
The stage near-optimal share is given by averaging $Q(x)$, weighted by gold interval width, over a given budget interval $I$. We additionally compute each opening's stage mean strength,
\begin{equation}
 A_i=|I|^{-1}\int_I F_i(x)\,dx,
\end{equation}
and count how many openings achieve at least $95\%$ of the highest stage mean. If two openings take turns leading substantially across different budget sub-intervals, both may qualify on stage mean strength even while the contemporaneous near-optimal share remains low at every single budget point.

\paragraph{Dominance and lead persistence.}
To identify runaway imbalanced openings, we compute each fixed opening $i$'s budget-averaged dominance across the full window and take the maximum over all openings as maximum dominance. Furthermore, for that most dominant opening, we measure the longest uninterrupted budget span during which it outperforms at least half of its rivals ($D_i(x)\ge 0.5$) as a proportion of the full budget window, defined as longest majority lead, distinguishing sustained front-running suppression from intermittent overtaking.

\paragraph{Endgame degrees of freedom and path lock-in.}
Static endgame distributions often mask stark differences in process freedom. Consider two systems, each with four equiprobable openings and four equiprobable endgame archetypes: in System~A, each opening maps deterministically to a unique endgame, whereas in System~B, every opening transitions equiprobably to all four endgames. Their marginal endgame distributions are identical, yet their strategic experiences are completely different. Representing a lineup's trait profile by its vector of highest activated trait tiers $Y$, we measure profile dispersion via Shannon entropy $H(Y)$ and take its exponential $\exp H(Y)$ as the effective number of trait profiles. Intuitively, this is the number of equally likely profiles equivalent in entropy to the observed distribution. Given the starting board, how much effective strategic space remains (1 in System~A versus 4 in System~B) is captured by the conditional effective number of trait profiles $\exp H(Y\mid X)$, which is defined when conditioning on the opening $X$. The natural logarithm of their ratio is the mutual information (MI) between opening and endgame profile, $I(X;Y)=H(Y)-H(Y\mid X)$, where larger mutual information signifies stronger opening-to-endgame lock-in.

\paragraph{Transition flexibility and identification of key transitional units.}
Three supplementary metrics are introduced to further characterize the magnitude and feasibility of pivoting: (1) trait contribution distance, by which two endgame lineups' vectors of utility contributions across active traits are compared to distinguish substantive core-archetype shifts from minor splash adjustments. (2) Bench pivot share, measuring the proportion of paths where a single legal deployment from the bench changes the active trait profile while at least $95\%$ of current strength is preserved. And (3) target-trait drop under exclusion, in which paired counterfactual experiments (purchase allowed versus purchase blocked) are conducted to quantify the net causal contribution of a specific transitional unit to reaching a target trait tier.

\section{Simulation Study}

We construct a controlled synthetic auto battler system, before turning to historical commercial releases, to address two central mechanistic questions and test the diagnostic power of our balance metrics: first, how does the bench mechanism affect lineup strength, opening fairness, and strategic degrees of freedom? Second, what diminishing-returns pattern do its marginal effects follow as bench capacity expands?

\subsection{Simulation Setup}

The synthetic environment preserves the core sequential decisions of auto battlers, including leveling population capacity, swapping units for trait synergies, merging copies into higher star tiers, and purchasing low-cost transitional units. Under the assumptions of five independent shop slots, uniform sampling within each cost tier, and no cross-player pool contention, shop level jointly determines population cap and shop tier odds.

The synthetic system comprises 100 cross-trait units, where a single swap can simultaneously alter the activation status of multiple traits. Players can pursue multiple targets concurrently subject to bench capacity constraints. In simulation, opening acquisition and star-upgrade costs are solved exactly via dynamic programming, while remaining stochastic shop draws and trajectories are tracked by Monte Carlo simulation.

\begin{figure}[H]
\centering
\includegraphics[width=\linewidth]{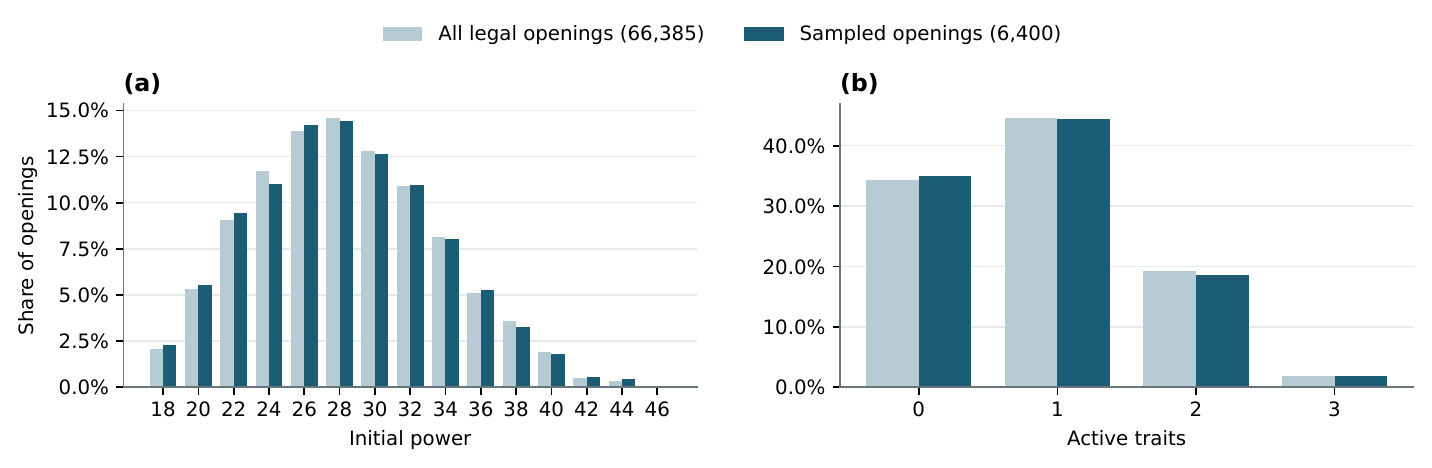}
\caption{Initial power and number of active traits for all 66,385 legal openings and a simple random sample of 6,400 openings drawn without replacement.}
\label{fig:opening-sample}
\end{figure}

To verify sampling representativeness, we draw a simple random sample of 6,400 openings without replacement from all $66{,}385$ legal three-unit openings. Figure~\ref{fig:opening-sample} shows that the sample closely matches the full population in both initial power and initial number of active traits, confirming that 6,400 random openings capture system-wide properties.

\subsection{Characteristics and Hotspot Diagnosis}

\begin{figure}[H]
\centering
\includegraphics[width=0.85\linewidth]{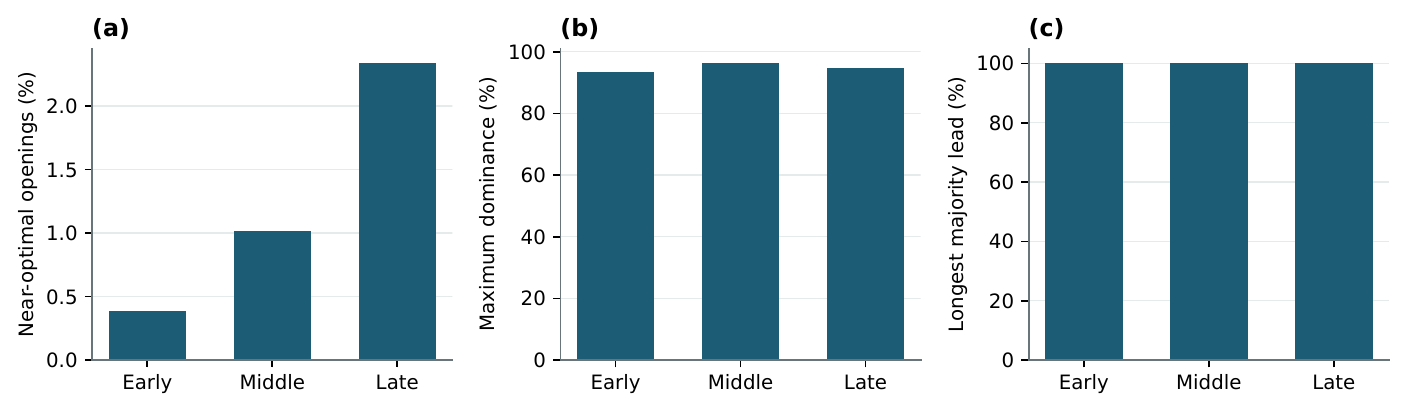}
\caption{Competition without a bench. Panel C follows the opening with the highest dominance in each stage. The three panels use the same gold intervals as Table~\ref{tab:sim_zero}.}
\label{fig:global}
\end{figure}

We first examine the zero-slot bench baseline: once a unit is swapped off the board, it is permanently discarded and must be rolled again later. The common budget window covered by all four bench capacities spans 89.11 to 406.57 gold, which we partition into equal early, middle, and late thirds. Table~\ref{tab:zero} summarizes all 13 evaluation metrics for the zero-bench system, while Table~\ref{tab:sim_zero} and Figure~\ref{fig:global} detail the competitive landscape across stages.

\begin{table}[H]
\centering
\small
\caption{System metrics for 6,400 random openings without a bench.}
\label{tab:zero}

\adjustbox{max width=\textwidth}{%
\begin{tabular}{lllr}
\toprule
No. & System metric & Unit & Estimate \\
\midrule
1 & Near-optimal share, full window & \% & 1.247 \\
2 & Near-optimal share, early & \% & 0.389 \\
3 & Near-optimal share, middle & \% & 1.018 \\
4 & Near-optimal share, late & \% & 2.335 \\
5 & Maximum dominance & \% & 93.654 \\
6 & Longest majority lead & \% & 87.965 \\
7 & Maximum dominance, tree & \% & NA \\
8 & Effective trait profiles & profiles & 8725.917 \\
9 & Effective profiles given start & profiles & 37.645 \\
10 & Mutual information & nats & 5.446 \\
11 & Trait contribution distance & ratio & 0.643 \\
12 & Bench pivot share & \% & 0.000 \\
13 & Target-trait drop under exclusion & percentage points & 3.391 \\
\bottomrule
\end{tabular}%
}

\end{table}

\begin{table}[H]
\centering
\small
\caption{Competition among 6,400 openings without a bench.}
\label{tab:sim_zero}

\adjustbox{max width=\textwidth}{%
\begin{tabular}{lrrrrrrr}
\toprule
Stage & Gold & Mean power & Best mean & Qualifiers & Near-best (\%) & Dominance (\%) & Longest run (\%) \\
\midrule
Early & 89.11--194.93 & 77.29 & 94.07 & 51 & 0.39 & 93.47 & 100.00 \\
Middle & 194.93--300.75 & 107.70 & 121.18 & 77 & 1.02 & 96.22 & 100.00 \\
Late & 300.75--406.57 & 121.04 & 134.38 & 124 & 2.34 & 94.83 & 100.00 \\
Full window & 89.11--406.57 & 102.01 & 115.89 & 57 & 1.25 & 93.65 & 87.97 \\
\bottomrule
\end{tabular}%
}

\end{table}

The results show that the zero-bench baseline is characterized by highly dispersed paths yet extremely scarce competitive openings. Although the near-optimal share rises from $0.39\%$ in the early stage to $2.34\%$ in the late stage, its full-window mean is only $1.25\%$. Full-window maximum dominance reaches $93.65\%$, and the leading opening continuously outperforms more than half of all rivals across a span of 279.26 gold, accounting for $87.97\%$ of the full window. Table~\ref{tab:sim_access} disaggregates stage qualification by initial trait activation: out of all 6,400 openings, 158 qualify in at least one stage and only 14 qualify in all three. The late-stage qualification rate is merely $0.04\%$ (1 opening) among the 2,238 openings starting with no active traits. Notably, it is far below the $2.96\%$ (123 openings) among starts with at least one active trait. Comeback opportunities remain heavily concentrated among openings that begin with an active synergy, even as late-game competition widens only slightly. Lowering first-tier trait activation thresholds should be prioritized by designers seeking to improve weak starts.

\begin{table}[H]
\centering
\small
\caption{Stage qualification without a bench, by initial trait activation.}
\label{tab:sim_access}

\adjustbox{max width=\textwidth}{%
\begin{tabular}{lrrrrrr}
\toprule
Active traits & Openings & Early & Middle & Late & All three & Any stage \\
\midrule
None & 2,238 & 2 (0.09) & 0 (0.00) & 1 (0.04) & 0 (0.00) & 2 (0.09) \\
One or more & 4,162 & 49 (1.18) & 77 (1.85) & 123 (2.96) & 14 (0.34) & 156 (3.75) \\
All openings & 6,400 & 51 (0.80) & 77 (1.20) & 124 (1.94) & 14 (0.22) & 158 (2.47) \\
\bottomrule
\end{tabular}%
}

\end{table}

Regarding profile diversity (Table~\ref{tab:sim_screen}), 29,436 distinct trait profiles, corresponding to 8,725.92 effective trait profiles, are observed near 400 gold. Yet the effective count drops sharply to 37.64 (mutual information of 5.45 nats), conditional on the opening. This indicates a system that is relatively constrained per individual trajectory while combinatorially sprawling in aggregate.

\begin{table}[H]
\centering
\small
\caption{System outcomes without a bench.}
\label{tab:sim_screen}

\adjustbox{max width=\textwidth}{%
\begin{tabular}{lrr}
\toprule
Measure & $\approx$ 400 gold & At step 12 \\
\midrule
Mean power & 126.98 & 161.22 \\
Observed trait profiles & 29,436 & 25,962 \\
Effective trait profiles & 8725.92 & 7617.88 \\
Effective profiles given the opening & 37.64 & 41.17 \\
Mutual information (nats) & 5.45 & 5.22 \\
Mean trait contribution distance & 0.643 & 0.642 \\
Most frequent profile (\%) & 0.25 & 0.36 \\
Inventory pivot (\%) & 0.00 & 0.00 \\
\bottomrule
\end{tabular}%
}

\end{table}

To test causal identification of key transitional units, an independent zero-bench simulation reveals that paths holding unit 56 when first reaching a full board achieve four or more L1 units by step 12 at a rate of $27.38\%$, versus only $4.74\%$ for paths without unit 56. We perform paired exclusion under identical random seeds across openings not initially containing unit 56 (Table~\ref{tab:sim_guide}) to eliminate selection bias, where openings already inclined toward L1 are more likely to purchase unit 56. Blocking purchases of unit 56 reduces from 121,610 to 68,154 the number of paths reaching four L1 units, a net drop of 3.39 percentage points. This confirms that unit 56 acts as a pivotal hub guiding other openings into the L1 archetype, enabling designers, by adjusting the individual value or acquisition cost of such hub nodes, to fine-tune target-trait adoption rates.

\begin{table}[H]
\centering
\small
\caption{Reaching at least four L1 units at step 12 without a bench.}
\label{tab:sim_guide}

\adjustbox{max width=\textwidth}{%
\begin{tabular}{lrrr}
\toprule
Group & Paths & Hits & Rate (\%) \\
\midrule
Unit 56 present at first full board & 252,650 & 69,167 & 27.38 \\
Unit 56 absent at first full board & 1,385,750 & 65,641 & 4.74 \\
Purchase allowed & 1,576,192 & 121,610 & 7.72 \\
Purchase blocked & 1,576,192 & 68,154 & 4.32 \\
\bottomrule
\end{tabular}%
}

\end{table}

\subsection{Fairness Impact and Marginal Effects of the Bench Mechanism}

Across the same 6,400 random openings, we further compare bench capacities of 0, 1, 3, and 6 slots. Whenever an empty slot is available, the agent may pre-purchase a high-value secondary candidate encountered while rolling for its primary target and store it on the bench.

\begin{table}[H]
\centering\small
\caption{Competition among 6,400 openings by bench capacity.}
\label{tab:sim_bench}
\begin{tabular}{rrrrrrr}
\toprule
& \multicolumn{4}{c}{Middle third (194.93--300.75 gold)}
& \multicolumn{2}{c}{Full window} \\
\cmidrule(lr){2-5}\cmidrule(lr){6-7}
Slots & Mean power & Qualifiers & Near-best (\%) & Dom. (\%)
      & Near-best (\%) & Dom. (\%) \\
\midrule
0 & 107.70 & 77 & 1.02 & 96.22 & 1.25 & 93.65 \\
1 & 110.94 & 43 & 0.59 & 98.34 & 0.58 & 92.52 \\
3 & 111.36 & 53 & 0.62 & 97.98 & 0.63 & 92.93 \\
6 & 111.48 & 56 & 0.66 & 97.82 & 0.65 & 93.58 \\
\bottomrule
\end{tabular}

\end{table}

Table~\ref{tab:sim_bench} uncovers a counterintuitive finding: adding the first bench slot markedly raises overall strength while worsening opening fairness in the middle stage. Specifically, moving from 0 to 1 slot lifts middle-stage mean power from 107.70 to 110.94 ($+3.24$), yet raises the highest opening's middle-stage mean power from 121.18 to 125.48 ($+4.30$). Middle-stage qualifiers plummet from 77 to 43 and middle-stage maximum dominance is pushed from $96.22\%$ to $98.34\%$ by this disproportionate benefit to front-runners (whereas full-window maximum dominance dips slightly from $93.65\%$ to $92.52\%$, confirming that the gap-widening effect is concentrated in the mid game).The underlying mechanism is corroborated by the 21 openings starting with three L2 units (2,688 paths each): without a bench, only $16.82\%$ (452 paths) complete the six-unit top L2 tier by step 3. With a single bench slot, players can opportunistically hold key L2 pieces along the way, sending that completion rate soaring to $46.28\%$ (1,244 paths). By step 8, the one-slot group reaches 130.87 power at a cost of just 293.12 gold, whereas the zero-slot group must spend 342.59 gold to reach 131.81 power.

\begin{figure}[H]
\centering
\includegraphics[width=0.85\linewidth]{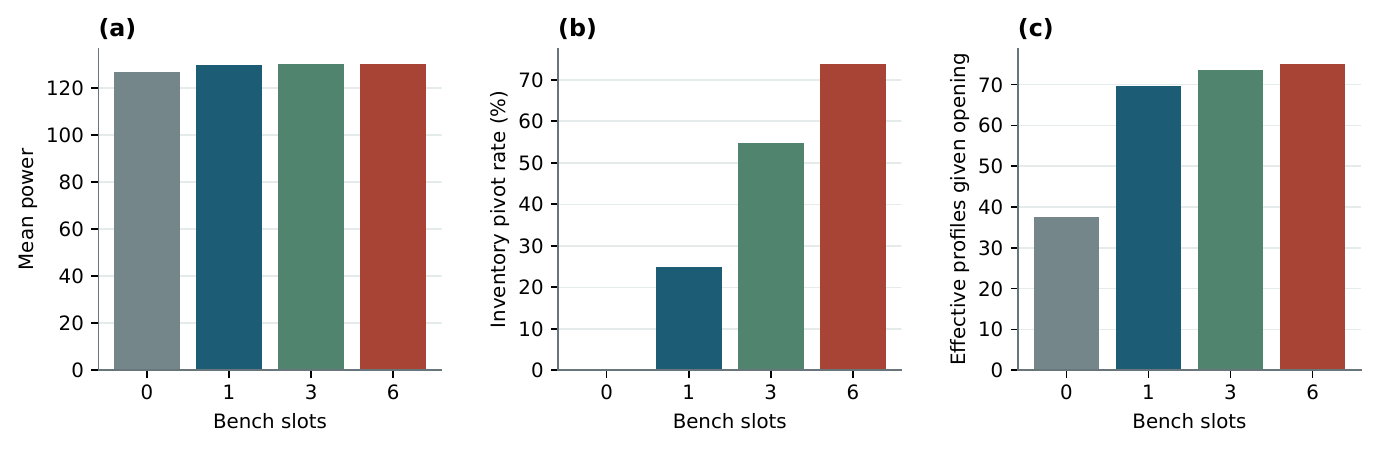}
\caption{Mean power, inventory pivot rate, and effective trait profiles
conditional on the opening at 406.57 gold.}
\label{fig:bench}
\end{figure}

On the other hand, the marginal effects of expanding bench capacity diverge sharply between ``power gain'' and ``transition flexibility'' (Table~\ref{tab:sim_budget}, Figure~\ref{fig:bench}). Expanding from 1 to 3 and then to 6 slots adds only 0.42 and 0.12 points to middle-stage mean power, nearing saturation. Yet at the 400-gold budget, bench pivot share leaps from $25.07\%$ with 1 slot to $54.96\%$ with 3 slots and $74.05\%$ with 6 slots.

\begin{table}[H]
\centering\small
\caption{Power and flexibility at matched gold budgets.}
\label{tab:sim_budget}
\begin{tabular}{rrrrrrr}
\toprule
Gold & Slots & Mean power & Pivot (\%) & Effective profiles & Given opening & Distance \\
\midrule
400    & 0 & 126.28 &  0.00 & 8739.88 & 37.41 & 0.643 \\
400    & 1 & 129.08 & 25.07 & 9223.10 & 69.44 & 0.678 \\
400    & 3 & 129.46 & 54.96 & 9650.11 & 73.60 & 0.680 \\
400    & 6 & 129.58 & 74.05 & 9949.08 & 75.00 & 0.681 \\
\bottomrule
\end{tabular}
\end{table}

The rapid decay in marginal power returns stems from capacity utilization saturation and capital lock-up (Table~\ref{tab:sim_endbench}). By step 12, $93.08\%$ of three-slot paths have a full bench, whereas six-slot paths occupy an average of only 4.69 slots, with full-bench frequency dropping to $37.00\%$. Meanwhile, pre-purchasing bench candidates requires paying full price up front: the 1-, 3-, and 6-slot groups tie up an average of 4.33, 6.83, and 8.58 gold on the bench at step 12, crowding out immediate rolling and leveling budgets (total mean expenditure over 12 steps is 756.67 gold for the 0-slot group versus 628.65 gold for the 6-slot group).

\begin{table}[H]
\centering\small
\caption{Bench use and lineup outcomes after twelve decisions.}
\label{tab:sim_endbench}
\resizebox{\linewidth}{!}{%
\begin{tabular}{rrrrrrrrrr}
\toprule
Slots & Mean cost & Power & Occupied & Full (\%) & Pivot (\%)
      & Effective profiles & Given opening & MI (nats) & Distance \\
\midrule
0 & 756.67 & 161.22 & 0.00 & N/A   &  0.00 & 7617.88 & 41.17 & 5.22 & 0.642 \\
1 & 662.73 & 156.57 & 1.00 & 99.80 & 16.68 & 7977.69 & 70.59 & 4.73 & 0.676 \\
3 & 639.16 & 154.96 & 2.91 & 93.08 & 37.40 & 8282.37 & 74.17 & 4.72 & 0.678 \\
6 & 628.65 & 154.17 & 4.69 & 37.00 & 58.03 & 8496.98 & 75.49 & 4.72 & 0.680 \\
\bottomrule
\end{tabular}}
\end{table}

Examining marginal gains per additional slot (Table~\ref{tab:bench}), the first slot increases conditional effective profiles at step 12 by 29.42 (31.89 at 400 gold), whereas expanding from 3 to 6 slots adds only 0.44 per slot (0.47 at 400 gold). Nevertheless, those final three slots still raise the 400-gold bench pivot rate by an average of 6.39 percentage points per slot. Overall, the simulation study confirms that our metric framework decouples the distinct transmission channels of mechanical changes across power ceiling, opening fairness, and pivoting flexibility.

\begin{table}[H]
\centering\small
\caption{Mean change per additional bench slot.}
\label{tab:bench}
\begin{tabular}{lrrrrrrr}
\toprule
& \multicolumn{3}{c}{Middle third} & \multicolumn{3}{c}{$\approx$ 400 gold} & Step 12 \\
\cmidrule(lr){2-4}\cmidrule(lr){5-7}
Slots & Power & Near-best (pp) & Dom. (pp) & Power & Pivot (pp) & Profiles & Profiles \\
\midrule
0 to 1 & 3.240 & -0.426 &  2.120 & 2.773 & 24.881 & 31.889 & 29.416 \\
1 to 3 & 0.211 &  0.013 & -0.184 & 0.164 & 14.893 &  2.068 &  1.789 \\
3 to 6 & 0.039 &  0.014 & -0.051 & 0.062 &  6.389 &  0.468 &  0.442 \\
\bottomrule
\end{tabular}
\end{table}

\section{Real Data Analysis}

\subsection{Data Collection}

To validate our theoretical framework within a real commercial game ecosystem, we conduct an empirical study on the world's most representative auto battler, \emph{Teamfight Tactics} (TFT), addressing three central questions: first, how can model-implied parameters be recovered from live matches while preserving within-match ranking accuracy? Second, can the valuation model transfer robustly to the static design tables of entirely new sets without match data from those sets? Third, how do underlying system balance metrics translate into macro-level community player evaluations?

We integrate three independent data sources to address the questions.
\paragraph{Real match data}: Across 10 releases (S3, S3.5, S4, S6, S6.5, S7, S8, S16, S17, and S18), 21,520 complete eight-player matches and final placements were collected from public GitHub and Kaggle repositories. At the match level, they were partitioned into training (15,650 matches), calibration (1,956 matches), and test (3,914 matches) sets.
\paragraph{Cross-set static numerical configurations}: For 25 official releases spanning S1 through S18 plus 7 mid-set updates, unit statistics, ability descriptions, and trait tier configurations were extracted from CommunityDragon. Cross-set simulation under unified shop rules is thus enabled.
\paragraph{Community player set ratings}: We compiled and cleaned ten-point set rating lists from player forums. Accounting for sample-size differences across lists, let $s_{rb}$ and $n_{rb}$ denote the mean rating and vote count of set $r$ on list $b$. We pool ratings via vote-weighted averaging to obtain each set's composite rating $s_r$ and total vote count $n_r$
\[
 s_r=\frac{\sum_b n_{rb}s_{rb}}{\sum_b n_{rb}},\qquad n_r=\sum_b n_{rb}.
\]
The pooled dataset covers 12 sets (S1 through S11 and S14) totaling 147,240 votes. Five of these sets (S3, S4, S6, S7, and S8) have real training matches, while the remaining seven are evaluated completely zero-shot using only their static design tables and cross-set transferred parameters.
See detailed sources and patch lists appear in Appendices~D and~E.
 
\subsection{Construction of Valuation Models}

In real auto battlers, units possess complex combat attributes and trait interactions that preclude arbitrary a priori strength assignments. While standard machine learning models can directly predict endgame placements~\citep{casian2020,phommee2026}, and prior esports research often relies on character embeddings to represent heroes~\citep{ringer2023}, black-box embeddings not only lack interpretability but also lose transferability whenever a new set rotates the unit roster. Addressing the pre-release auditing needs of game designers, we dispense with unit-ID embeddings and build an interpretable statistical learning model grounded exclusively in cross-set generalizable numerical and structural features.

Specifically, each lineup is mapped to a 29-dimensional feature vector $\x$ covering topological features of activated traits, stun/shield durations, attribute-by-star-level interaction terms, base combat statistics (health, attack damage, armor, magic resistance, attack speed, attack range, mana, critical strike attributes, etc.), and population and star-level investment. Every pair of lower-placing ($B$) and higher-placing ($A$) boards forms a training observation, using observed placements within each eight-player match. We estimate model-implied parameters $\beta$ via intercept-free $L_2$-regularized pairwise logistic regression
\[
 \widehat\beta=\arg\min_\beta\left\{
 \frac1N\sum_{(A,B)}\log\left[1+\exp\left\{-\beta^{\mathsf T}
 ((x_A-x_B)/s)\right\}\right]+\lambda\|\beta\|_2^2\right\},
\]
where $\lambda=0.0025$, $N$ is the total number of pairs, and $s$ is the column-wise training standard deviation scaling vector. To map utility differences into win probabilities, a positive calibration multiplier is subsequently fitted on the held-out calibration set. On identical features and pairwise targets, in parallel, we train a gradient boosted tree model (XGBoost) to capture nonlinear interactions. The tree model rescores the exact same paths for robustness cross-validation while the linear model drives purchasing decisions, in subsequent simulations.

Table~\ref{tab:parameters} reports calibrated parameters for the single-set S6 model (test-set pairwise accuracy $83.34\%$, log loss 0.358) alongside the pooled model. Table~\ref{tab:prediction} presents ranking performance on the shared test set: across all held-out pairs, pooled accuracy reaches $81.30\%$ for the linear model ($81.44\%$ train, $81.15\%$ calibration) and $81.34\%$ for XGBoost, with log losses of 0.414 and 0.399, respectively. Crucially, under strict cross-set holdout testing (Transfer) that excludes an entire set family from training and calibration, the linear model and XGBoost still sustain high accuracies of $80.66\%$ and $80.88\%$, demonstrating that a valuation framework grounded in generalizable attributes and active traits achieves strong zero-shot transferability. On closely matched pairs with identical population and nominal copy costs within $10\%$ (Matched), transfer accuracy naturally moderates to $57.63\%$ (linear) and $56.77\%$ (tree), reflecting the inherent boundary of static attributes when capturing items, positioning, and intricate ability interactions.

\begin{table}
\centering
\small
\caption{Pairwise logistic estimates for Set 6 and the pooled model.}
\label{tab:parameters}

\adjustbox{max width=\textwidth}{%
\begin{tabular}{lrrrr}
\toprule
Feature & S6 SD & S6 beta & S6 calibrated & Pooled calibrated \\
\midrule
Population & 0.943 & 0.620 & 0.610399 & 0.308035 \\
Two-star units & 1.938 & 0.142 & 0.067903 & 0.057334 \\
Three-star units & 1.531 & 0.052 & 0.031524 & 0.289136 \\
Base cost & 6.499 & 0.350 & 0.049941 & 0.095050 \\
Cost of all copies & 23.584 & 0.806 & 0.031724 & 0.034347 \\
Health & 1004.936 & 0.683 & 0.000631 & 0.000143 \\
Attack damage & 87.182 & -0.243 & -0.002590 & -0.001379 \\
Armor & 47.732 & -0.198 & -0.003845 & -0.002688 \\
Magic resistance & 47.732 & -0.198 & -0.003845 & -0.001179 \\
Attack speed & 1.013 & 0.205 & 0.187523 & 0.179468 \\
Attack range & 5.384 & -0.143 & -0.024591 & -0.012092 \\
Starting mana & 114.966 & 0.245 & 0.001977 & 0.000914 \\
Mana & 187.744 & -0.321 & -0.001586 & -0.000396 \\
Critical hit chance & 0.259 & -0.182 & -0.649789 & -0.614447 \\
Critical damage multiplier & 1.348 & -0.182 & -0.124959 & -0.112222 \\
Health at two stars & 1575.753 & 0.610 & 0.000359 & 0.000238 \\
Health at three stars & 988.811 & 0.414 & 0.000388 & 0.000115 \\
Attack damage at two stars & 127.927 & 0.025 & 0.000185 & 0.002167 \\
Attack damage at three stars & 81.454 & 0.487 & 0.005544 & 0.004725 \\
Stun duration & 1.914 & 0.081 & 0.039062 & 0.065193 \\
Stun duration observed & 1.201 & -0.045 & -0.035072 & -0.110391 \\
Shield duration & 1.853 & -0.026 & -0.013103 & -0.041832 \\
Shield duration observed & 0.463 & -0.026 & -0.052413 & 0.083931 \\
Distinct active traits & 1.863 & 0.022 & 0.011017 & 0.025516 \\
Shared pairs in active traits & 5.299 & 0.143 & 0.024958 & 0.047009 \\
Active traits with at least two units & 1.438 & -0.052 & -0.033508 & -0.014089 \\
Active trait count & 1.863 & 0.022 & 0.011017 & 0.025516 \\
Attained tiers in active traits & 1.932 & 0.384 & 0.184162 & 0.020558 \\
\bottomrule
\end{tabular}%
}
\end{table}

\begin{table}
\centering
\small
\caption{Placement prediction on the same held-out pairs.}
\label{tab:prediction}
\adjustbox{max width=\textwidth}{%
\begin{tabular}{llrrrrrr}
\toprule
Pairs & Model & Games & Comparisons & Pooled (\%) & Transfer (\%) & Pooled loss & Transfer loss \\
\midrule
All & Linear & 3914 & 109,592 & 81.295 & 80.656 & 0.414 & 0.426 \\
All & XGBoost & 3914 & 109,592 & 81.335 & 80.878 & 0.399 & 0.409 \\
Matched & Linear & 3402 & 8,404 & 59.495 & 57.627 & 0.668 & 0.679 \\
Matched & XGBoost & 3402 & 8,404 & 57.925 & 56.765 & 0.672 & 0.679 \\
\bottomrule
\end{tabular}%
}
\end{table}

\subsection{Cross-Set Comparison}

Applying the cross-set valuation model under unified shop rules across the common budget window of 81.59 to 474.12 gold, we systematically audited all 13 structural metrics across all 25 official releases.

\begin{figure}[H]
\centering
\includegraphics[width=.7\linewidth]{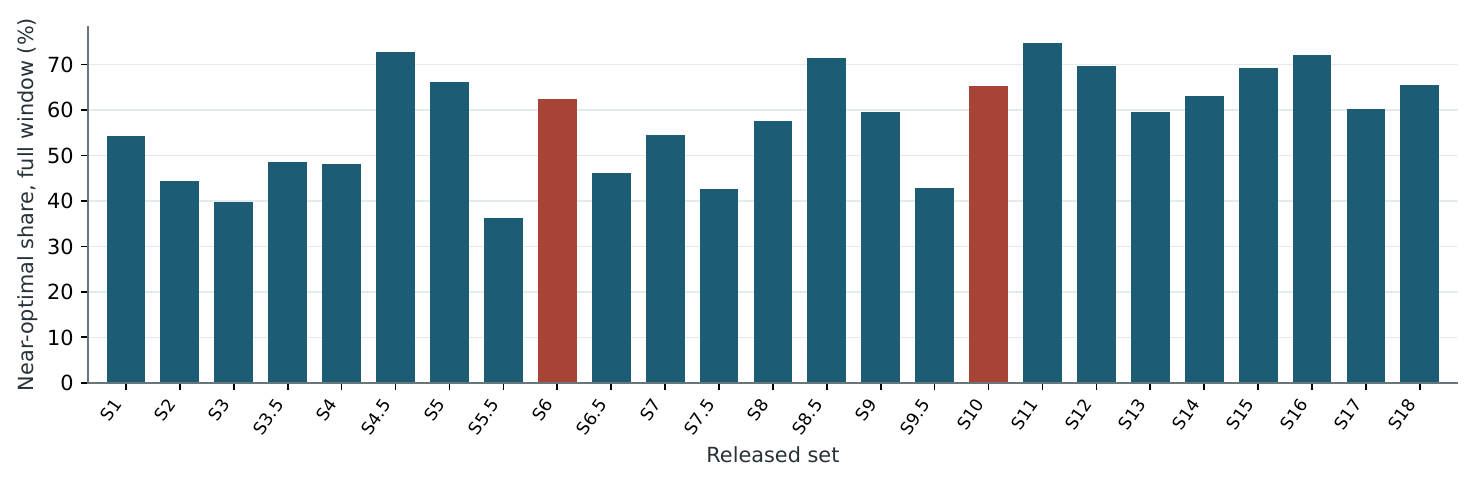}
\caption{Share of starts within 5\% of the best utility at the same budget.}
\label{fig:metric01}\label{fig:seasons}
\end{figure}

\begin{figure}[H]
\centering
\includegraphics[width=.7\linewidth]{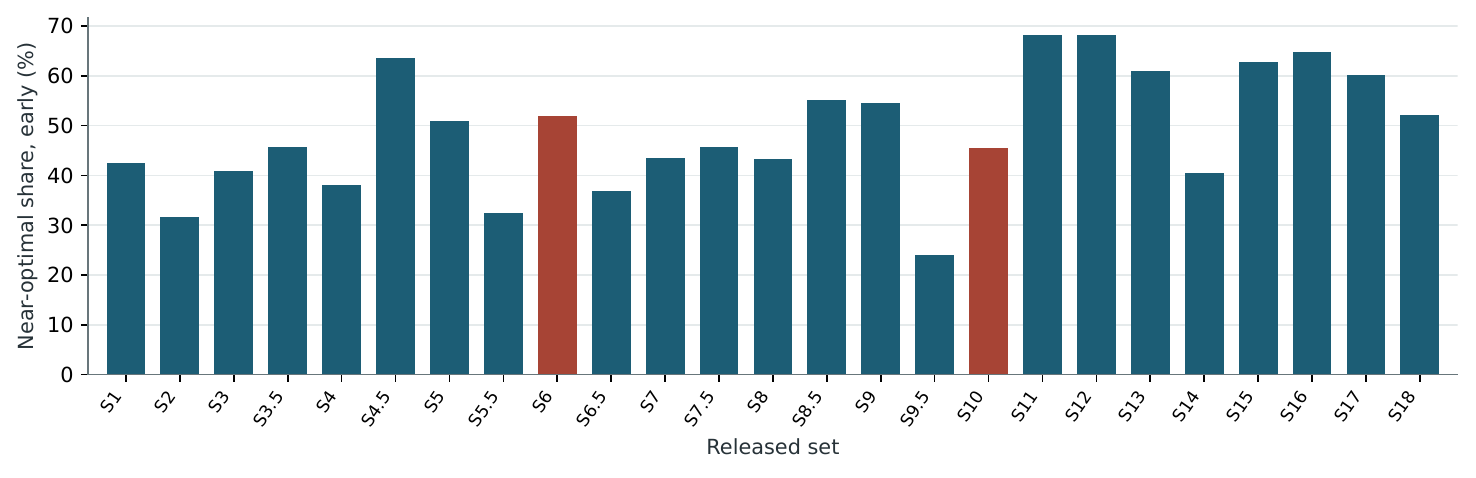}
\caption{Near-optimal share in the first third of the common budget window.}
\label{fig:metric02}
\end{figure}

\begin{figure}[H]
\centering
\includegraphics[width=.7\linewidth]{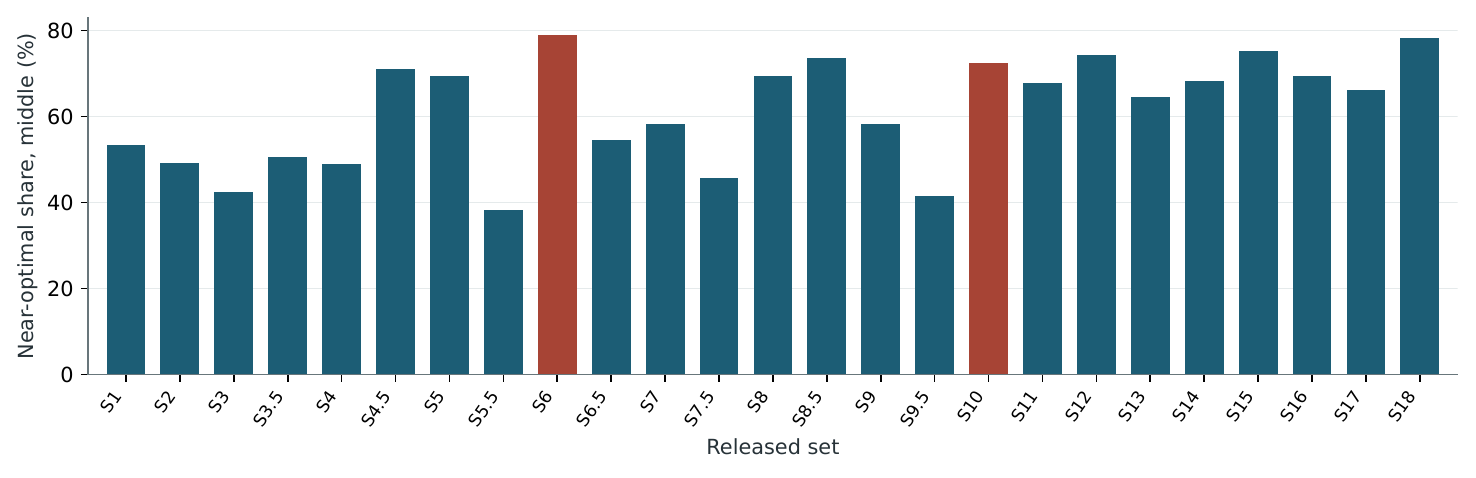}
\caption{Near-optimal share in the middle third of the common budget window.}
\label{fig:metric03}
\end{figure}

\begin{figure}[H]
\centering
\includegraphics[width=.7\linewidth]{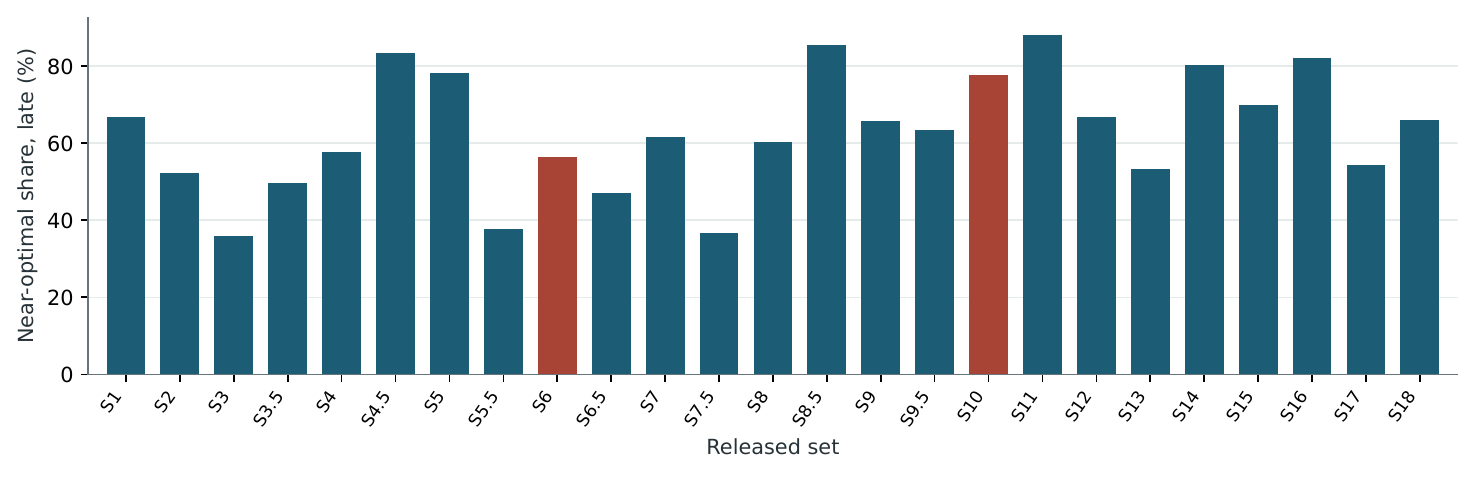}
\caption{Near-optimal share in the last third of the common budget window.}
\label{fig:metric04}
\end{figure}

\begin{figure}[H]
\centering
\includegraphics[width=.7\linewidth]{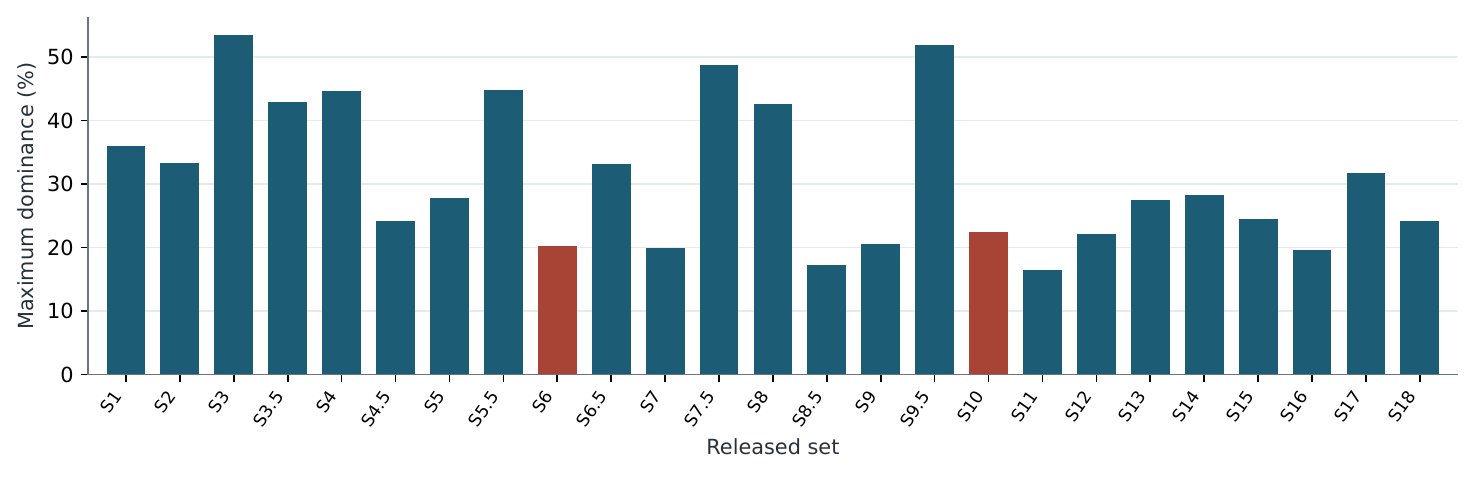}
\caption{Largest full-window dominance of any fixed start.}
\label{fig:metric05}
\end{figure}

\begin{figure}[H]
\centering
\includegraphics[width=.7\linewidth]{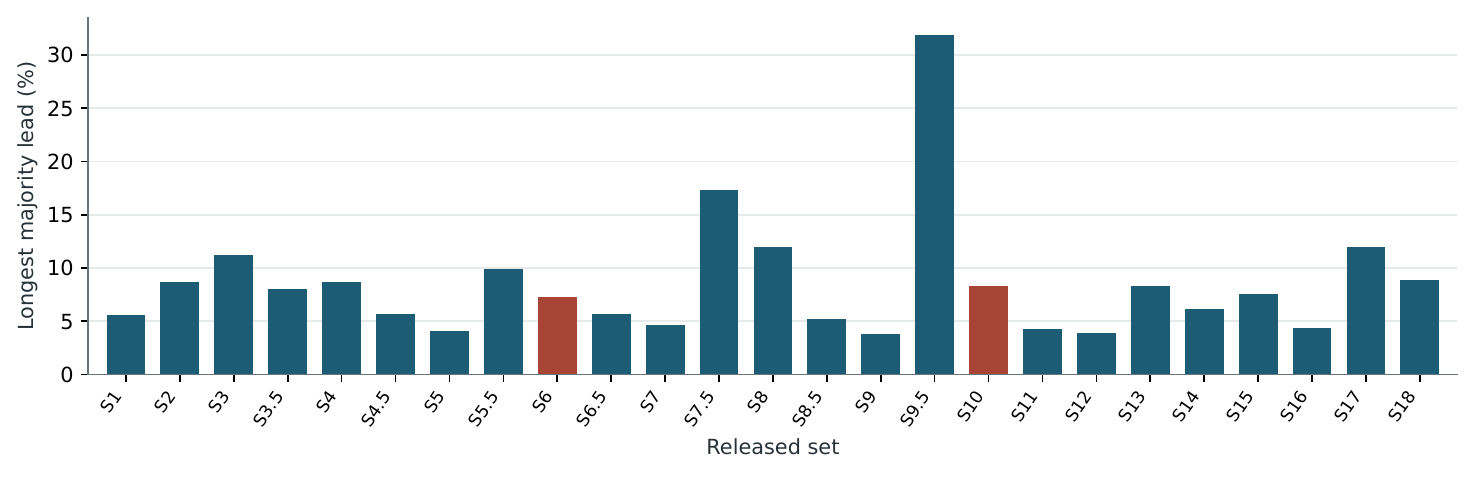}
\caption{Longest uninterrupted majority lead of the start with the highest full-window dominance.}
\label{fig:metric06}
\end{figure}

\begin{figure}[H]
\centering
\includegraphics[width=.7\linewidth]{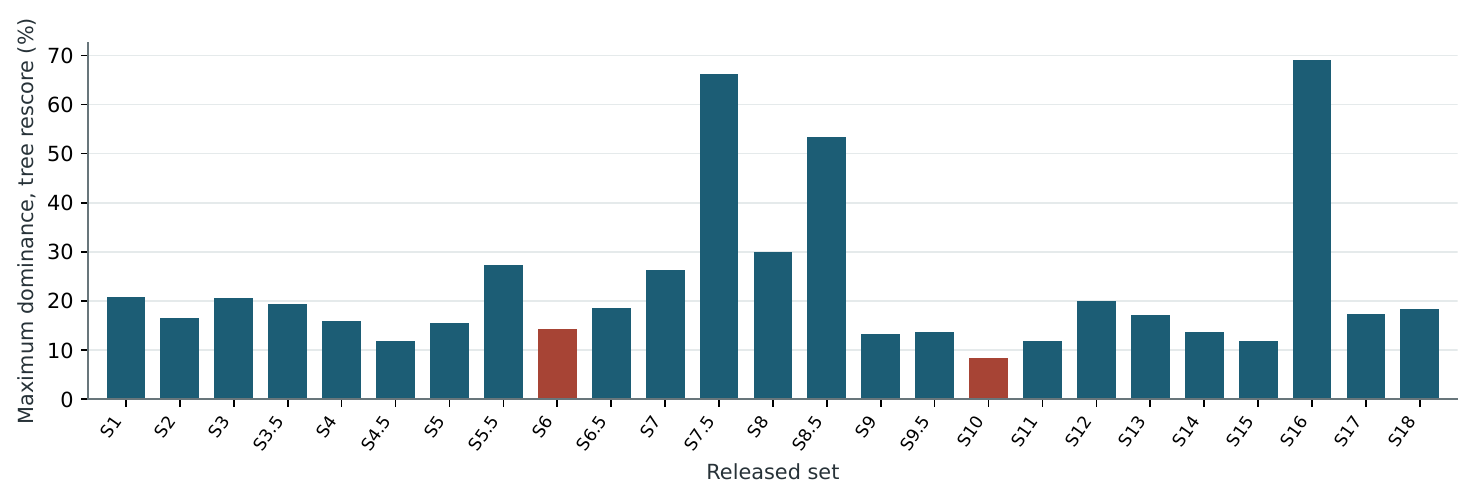}
\caption{Maximum dominance on the same paths under tree-model scoring.}
\label{fig:metric07}
\end{figure}

First, along the dimensions of matched-budget competitiveness and dominance (Figures~\ref{fig:metric01}--\ref{fig:metric07}), releases diverge sharply. The highest full-window near-optimal share ($74.65\%$) is posted by S11, rising to $88.09\%$ in the late stage. By contrast, only $36.23\%$ overall is averaged by S5.5 and remains stalled at $37.86\%$ late, that additional investment fails to broaden competitive parity being shown. More importantly, even among sets with low overall near-optimal shares, at distinct stages imbalance occurs: an early near-optimal share of just $23.95\%$ and the longest majority lead across all 25 sets ($31.89\%$) is had by S9.5, yet recovers to $63.35\%$ late, a need to inspect early snowballing tempo being indicated. Conversely, an average of $53.48\%$ of rivals across the full window is suppressed by the leading opening in S3 and the late near-optimal share remains as low as $36.02\%$, imbalance spanning the entire match being signified.

\begin{figure}[H]
\centering
\includegraphics[width=.7\linewidth]{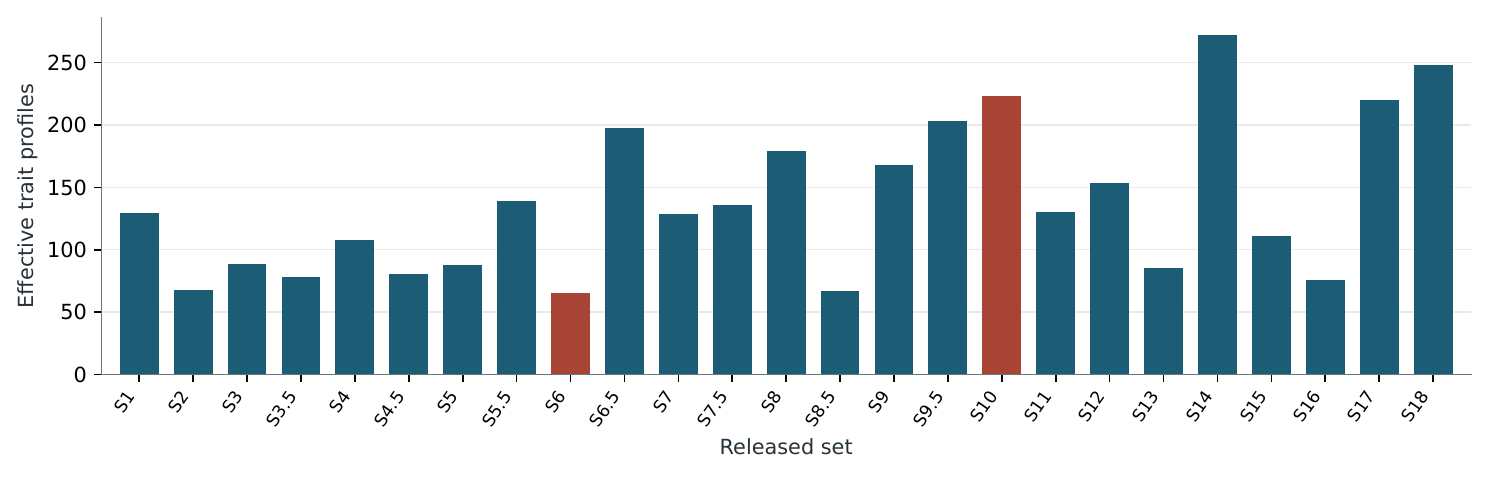}
\caption{Effective number of active trait profiles at 474.12 gold.}
\label{fig:metric08}\label{fig:diversity}
\end{figure}

\begin{figure}[H]
\centering
\includegraphics[width=.7\linewidth]{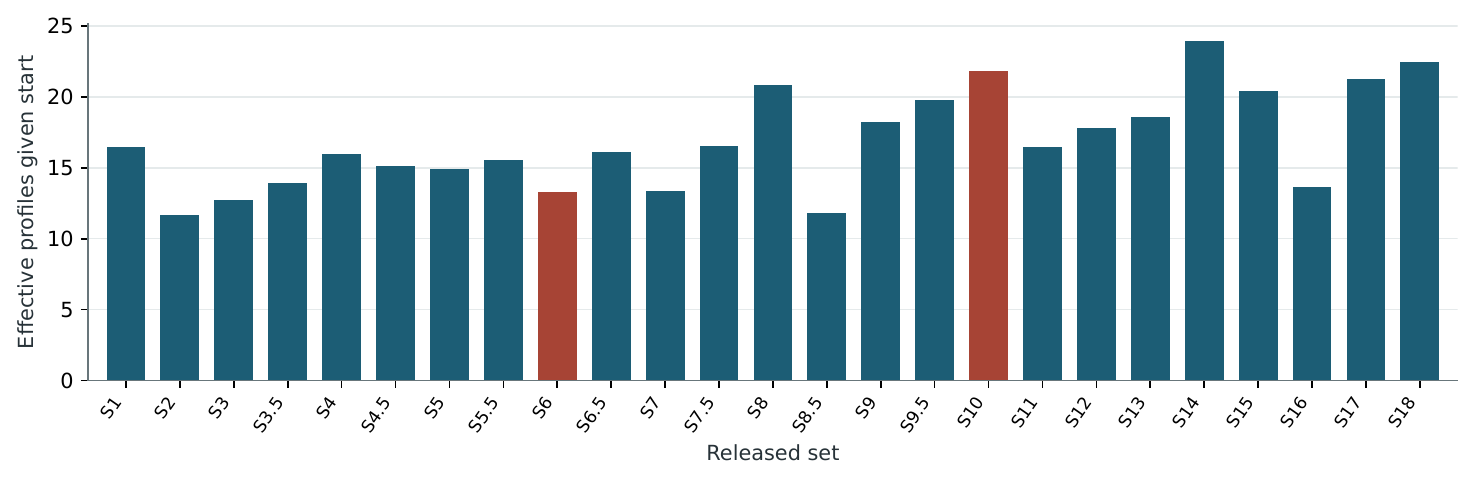}
\caption{Effective number of active trait profiles at 474.12 gold }
\label{fig:metric09}
\end{figure}

\begin{figure}[H]
\centering
\includegraphics[width=.7\linewidth]{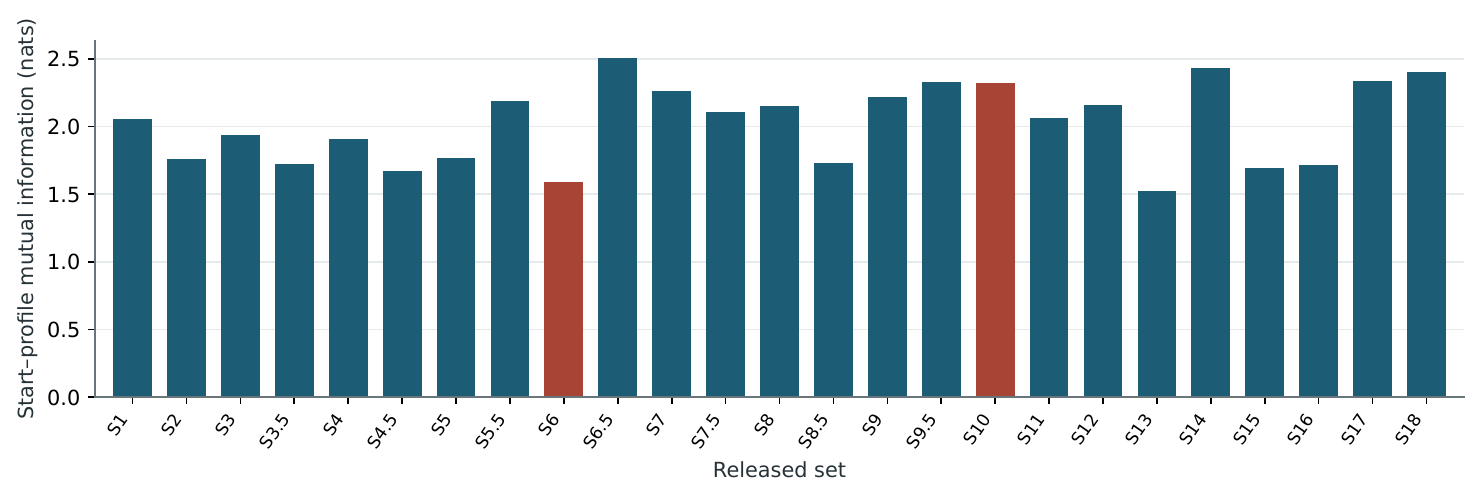}
\caption{Mutual information between the starting lineup and the active trait profile at 474.12 gold.}
\label{fig:metric10}
\end{figure}

Second, along the dimensions of endgame diversity and path lock-in (Figures~\ref{fig:metric08}--\ref{fig:metric10}), aggregate richness is not synonymous with single-match freedom. At the upper budget limit, S14 leads all releases in both overall effective trait profiles (272.20) and conditional effective profiles (23.93). Meanwhile, although S13 has a much more concise overall profile count (85.65), its conditional effective count still reaches 18.60, producing the lowest mutual information in the entire corpus (1.53 nats) and signaling high cross-opening interoperability. S6.5 presents a stark contrast: its overall effective profile count is high (197.95), yet conditioning on the opening slashes the effective count to 16.10, yielding the highest mutual information of all 25 releases (2.51 nats). This is a structural pattern of ``globally sprawling yet locally rigid.''

\begin{figure}[H]
\centering
\includegraphics[width=.7\linewidth]{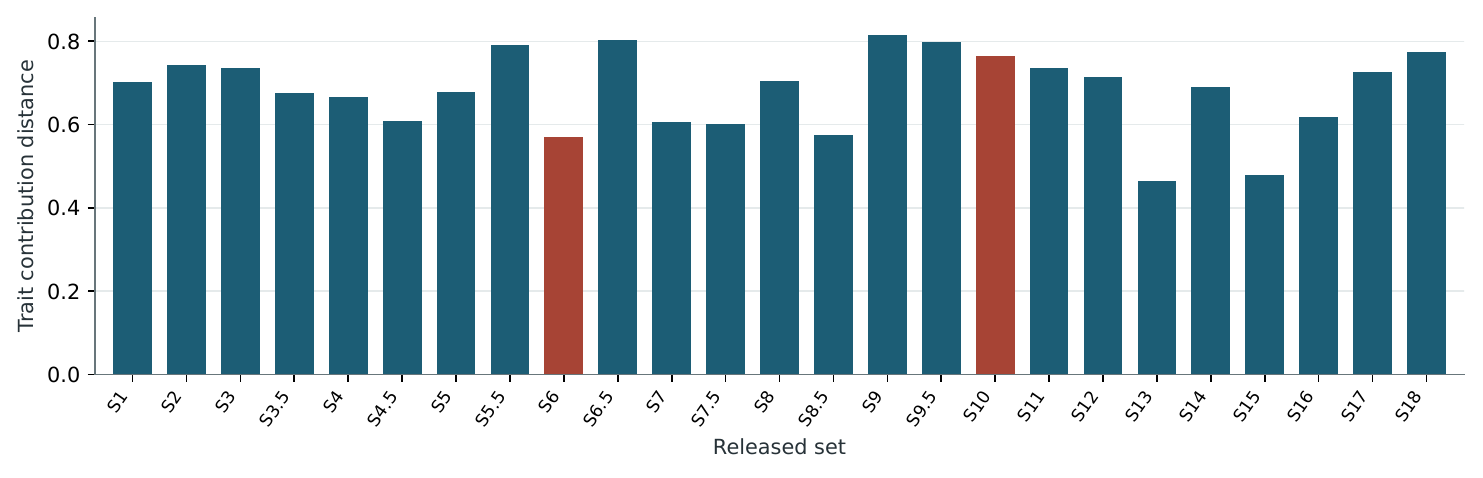}
\caption{Mean distance between two trait contribution vectors sampled independently at 474.12 gold.}
\label{fig:metric11}
\end{figure}

\begin{figure}[H]
\centering
\includegraphics[width=.7\linewidth]{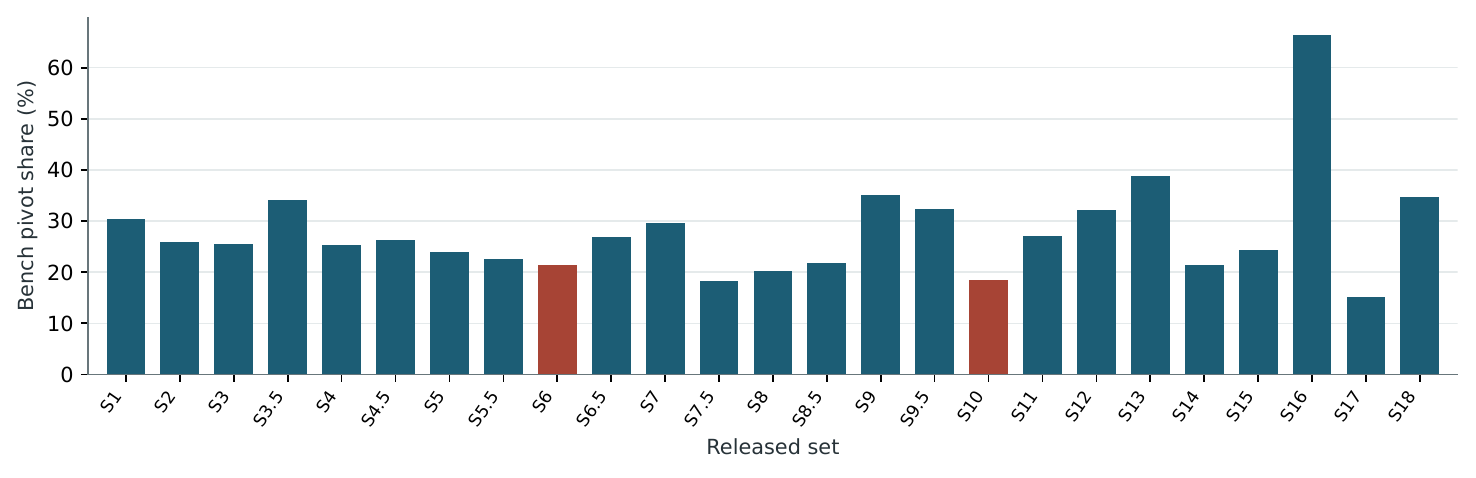}
\caption{Share of paths with a one-move inventory pivot at 474.12 gold that preserves at least 95\% of current utility and changes the active trait profile.}
\label{fig:metric12}
\end{figure}

\begin{figure}[H]
\centering
\includegraphics[width=.7\linewidth]{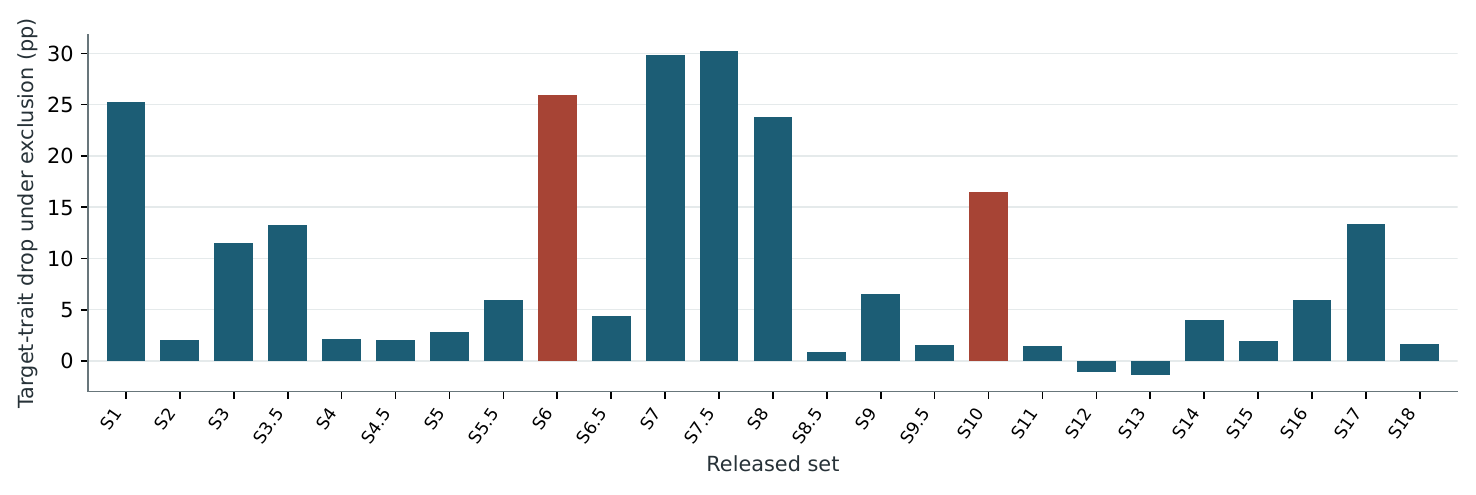}
\caption{Change in the probability of reaching the selected trait tier at step 12.}
\label{fig:metric13}
\end{figure}

Finally, S9 exhibits a mean trait contribution distance as high as 0.815 (versus 0.464 in S13), indicating more substantive differences in core utility sources across endgames, along the dimensions of transition flexibility and transitional bottlenecks (Figures~\ref{fig:metric11}--\ref{fig:metric13}). S17 stands at only $15.14\%$, whereas S16 achieves a bench pivot share of $66.41\%$. Further paired exclusion tests pinpoint transitional bottlenecks: in S7.5, excluding the focal transitional unit causes the rate of reaching 3 Lagoon at step 12 to plunge by 30.21 percentage points, whereas the corresponding test in S8.5 produces only a 0.85 percentage-point decline, revealing that S7.5's archetype assembly depends heavily on a single bridge unit and warrants alternative transitional pathways.

\subsection{System Structural Metrics and Community Player Ratings}

\begin{figure}[H]
\centering
\includegraphics[width=\linewidth]{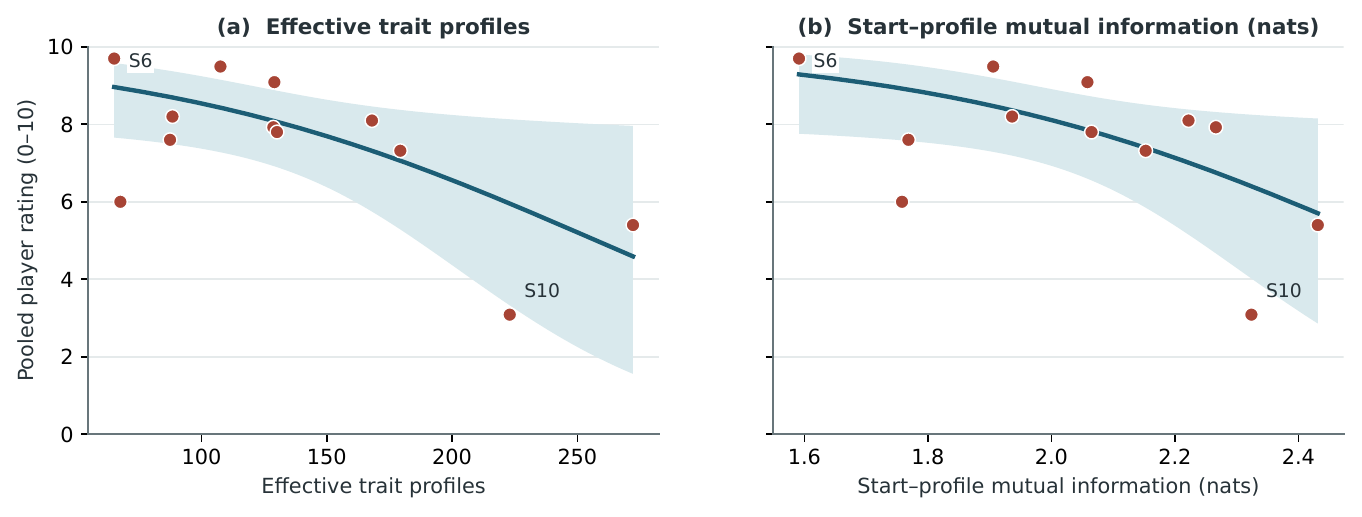}
\caption{Pooled player ratings across 12 sets against effective trait-profile count and start--profile mutual information. Each point represents one set. Lines and pointwise 95\% confidence bands back-transform the fitted mean logit and its limits to the ten-point scale.}
\label{fig:rating}
\end{figure}

To examine how these structural metrics influence macro-level player reception, we apply a logit transformation to the pooled ten-point ratings $s_r\in(0,10)$ of the 12 rated sets $z_r=\log[{s_r}/(10-s_r)]$,
ensuring fitted values remain bounded within the rating scale, and fit separate linear regressions $z_r=\alpha+\gamma q_r+\varepsilon_r$ for each system metric. For visualization, fitted curves and $95\%$ confidence bands are mapped back onto the ten-point scale via the inverse transformation $\widehat s(q)=10\{1+\exp[-(\widehat\alpha+\widehat\gamma q)]\}^{-1}$ (Figure~\ref{fig:rating}). Table~\ref{tab:ols} reports the logit slope per standard deviation increase in each metric alongside leave-one-set-out sign stability checks.

\begin{table}[H]
\centering
\small
\caption{Separate regressions of logit-transformed ratings on 13 system metrics.}
\label{tab:ols}
\adjustbox{max width=\textwidth}{%
\begin{tabular}{lrrrrr}
\toprule
Metric & Slope per SD & 95\% CI & t & pvalue & Same sign \\
\midrule
Near-optimal share, full window & -0.220 & [-1.029, 0.588] & -0.607 & 0.558 & 12 \\
Near-optimal share, early & 0.156 & [-0.660, 0.972] & 0.427 & 0.678 & 12 \\
Near-optimal share, middle & -0.152 & [-0.969, 0.664] & -0.416 & 0.686 & 10 \\
Near-optimal share, late & -0.439 & [-1.202, 0.324] & -1.282 & 0.229 & 12 \\
Maximum dominance & 0.184 & [-0.628, 0.997] & 0.506 & 0.624 & 11 \\
Longest majority lead & -0.063 & [-0.885, 0.759] & -0.172 & 0.867 & 11 \\
Maximum dominance, tree & 0.233 & [-0.574, 1.039] & 0.642 & 0.535 & 11 \\
Effective trait profiles & -0.711 & [-1.364, -0.057] & -2.423 & 0.036 & 12 \\
Effective profiles given start & -0.586 & [-1.298, 0.127] & -1.832 & 0.097 & 12 \\
Mutual information & -0.693 & [-1.356, -0.031] & -2.331 & 0.042 & 12 \\
Trait contribution distance & -0.650 & [-1.334, 0.034] & -2.119 & 0.060 & 12 \\
Bench pivot share & 0.342 & [-0.445, 1.129] & 0.967 & 0.356 & 12 \\
Target-trait drop under exclusion & 0.278 & [-0.522, 1.077] & 0.773 & 0.457 & 12 \\
\bottomrule
\end{tabular}%
}
\end{table}

The regression results reveal a highly consistent empirical regularity: well-received sets significantly exhibit two structural features. First, clear and concentrated endgame archetypes: each one-SD increase in effective trait profiles lowers the rating logit by an average of 0.711 ($95\%$ CI $[-1.364,-0.057]$, $t=-2.423$, $p=0.036$), indicating that players do not favor overly fragmented endgame ecosystems. Second, decoupling between openings and endgame destinations: each one-SD increase in opening--profile mutual information lowers the rating logit by an average of 0.693 ($95\%$ CI $[-1.356,-0.031]$, $t=-2.331$, $p=0.042$). Both metrics retain their negative slope across all 12 leave-one-set-out checks. Players value, in other words, having a clear set of recognizable capped destinations that can be flexibly entered, depending on mid-game draws, from diverse openings, a finding closely aligned with qualitative player interview studies of the card game \emph{Faeria} and \emph{Teamfight Tactics}~\citep{adinolf2019,feig2023}.

Metrics traditionally emphasized by numerical balancing (bench pivot share, lead persistence, maximum dominance, and matched-budget near-optimal share) show, by contrast, no statistically significant association with community ratings. For instance, the lowest-rated S10 (3.09) boasts a late-stage near-optimal share of $77.77\%$, far exceeding that of top-rated S6 (9.70, late near-optimal share $56.39\%$). This contrast mirrors the survey of 680 \emph{Guild Wars 2} players by \cite{pfau2024}: on a seven-point scale, players strongly agreed that every class should have at least one endgame-viable build (6.7), but showed minimal demand for strict numerical output equality across all builds (3.4).

\subsection{Comparison of Representative Sets}

\begin{figure}[h]
\centering
\includegraphics[width=\linewidth,height=.77\textheight,keepaspectratio]{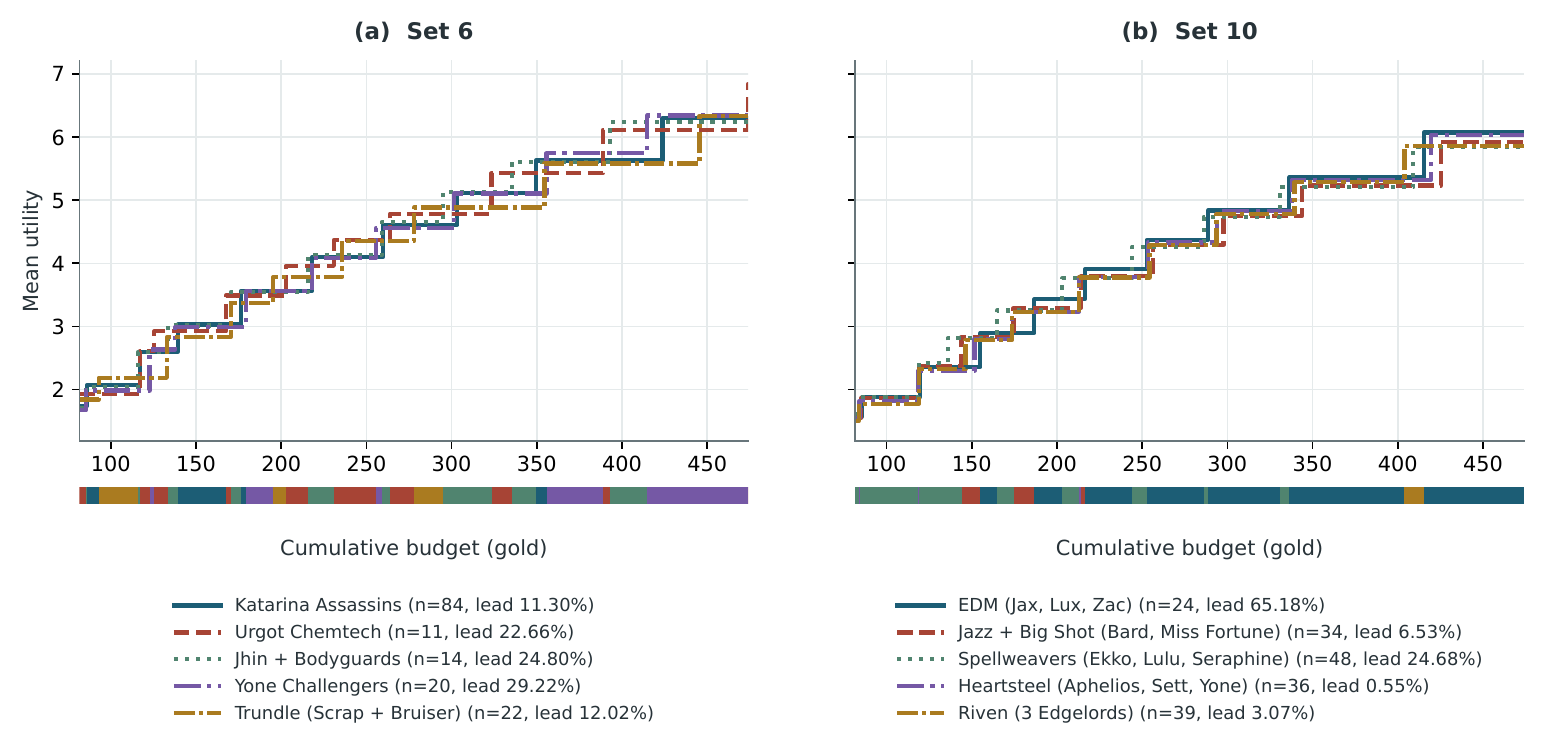}
\caption{Simulated growth of five team compositions per set over a budget of 81.59--474.12 gold. Paths use a three-slot bench and can match multiple groups based on core units and active traits at the upper budget limit. Each curve shows mean utility at the last step whose mean cumulative cost fits the budget. The colored strip marks the leader at each budget.}
\label{fig:growth}\label{fig:s6}
\end{figure}

In the highest-rated set (S6, 9.70) and the lowest-rated set (S10, 3.09), the evolution of mainstream compositions is compared to illuminate the micro-level mechanism behind this reception paradox. Five representative mainstream compositions are selected per set by referring to contemporaneous community guides and metagame discussions~\citep{meta6,meta10,edm10}. At the upper budget limit, simulated paths are grouped according to their core units and active traits. Across cumulative gold expenditure, each group's mean utility is tracked (Figure~\ref{fig:growth}, Table~\ref{tab:lineups}).

\begin{table}
\centering
\small
\caption{Lineup cores, budget leadership and mean utility at three gold budgets.}
\label{tab:lineups}
\setlength{\tabcolsep}{3pt}
\renewcommand{\arraystretch}{1.15}
\adjustbox{max width=\textwidth}{%
\begin{tabular}{lllrrrrrr}
\toprule
Set & Required units & Minimum tiers & n & Starts & Lead (\%) & 350 & 400 & 450 \\
\midrule
S6 & Ekko, Katarina, Shaco, Talon & 4 Assassin & 84 & 10 & 11.30 & 5.631 & 5.631 & 6.298 \\
S6 & Urgot & 3 Chemtech & 11 & 2 & 22.66 & 5.428 & 6.116 & 6.116 \\
S6 & Jhin & 2 Bodyguard & 14 & 6 & 24.80 & 5.610 & 6.235 & 6.235 \\
S6 & Yone & 2 Challenger & 20 & 7 & 29.22 & 5.106 & 5.744 & 6.342 \\
S6 & Trundle & 2 Scrap, 2 Bruiser & 22 & 7 & 12.02 & 4.884 & 5.582 & 6.340 \\
\midrule
S10 & Jax, Lux, Zac & 3 EDM & 24 & 6 & 65.18 & 5.359 & 5.359 & 6.075 \\
S10 & Bard, Miss Fortune & 2 Jazz, 2 Big Shot & 34 & 3 & 6.53 & 5.232 & 5.232 & 5.918 \\
S10 & Ekko, Lulu, Seraphine & 3 Spellweaver & 48 & 4 & 24.68 & 5.204 & 5.204 & 5.848 \\
S10 & Aphelios, Sett, Yone & 3 Heartsteel & 36 & 3 & 0.55 & 5.323 & 5.323 & 6.031 \\
S10 & Riven & 3 Edgelord & 39 & 3 & 3.07 & 5.286 & 5.286 & 5.864 \\
\bottomrule
\end{tabular}%
}
\end{table}

The leadership strip at the bottom of Figure~\ref{fig:growth} vividly exposes the fundamental ecological contrast between the two sets: in the acclaimed S6, the five mainstream compositions alternate leadership healthily along the budget axis, with every composition holding more than $10\%$ of the leadership range (from $11.30\%$ for 4 Assassin to $29.22\%$ for Challenger Yone). In poorly received S10, by contrast, a single archetype dominates. 3 EDM monopolizes $65.18\%$ of the budget leadership span, while 3 Heartsteel ($0.55\%$) and 3 Edgelord Riven ($3.07\%$) together account for only $3.62\%$, manifesting severe ecological dominance imbalance.

Full-opening structural metrics reinforce this diagnosis: S6 combines concise endgame archetypes (65.12 effective profiles) with low opening lock-in (mutual information of 1.59 nats), allowing diverse openings to transition smoothly into several clearly identifiable mainstream lines. S10, conversely, suffers from both severe endgame fragmentation (222.99 effective profiles) and elevated opening lock-in (2.32 nats), impeding cross-opening mobility. This micro-level case study echoes the macro-level regressions, jointly confirming that ``clear alternating mainstream archetypes and flexible opening-to-endgame decoupling'' represent key design determinants of player reception in auto battlers.

\section{Discussion and Conclusion}
We have validated an auto battler balance evaluation framework built on information-theoretic metrics, dynamic programming expected acquisition costs, and bipartite graph topology, through synthetic simulation and cross-set empirical analysis of \emph{Teamfight Tactics}. This section, adopting the perspective of game company and system designers, outlines how the framework can be operationalized for ecological forecasting and pre-release system evaluation, evaluates the strengths and boundaries of the methodology relative to traditional paradigms, and synthesizes the theoretical and managerial implications of our findings.

\subsection{Key Findings on Designer Perspectives}
Traditional numerical design often presumes that ``the more equal endgame strengths are, the better'' and ``the more lineup combinations exist, the better.'' Our simulation and empirical findings yield three new perspectives that revise these intuitions.

First, raising overall strength and improving opening fairness can be endogenously in conflict, and mechanical effects depend critically on the underlying trait topology. Across the 6,400 random openings in the synthetic system, adding the first bench slot lifts middle-stage mean power from 107.70 to 110.94, yet cuts middle-stage qualifiers from 77 to 43 (Table~6), because front-running openings exploit that first slot to pre-hold key pieces and accelerate completion. In the expanded-sample comparison of \emph{Teamfight Tactics} S6, however, adding the first bench slot causes the middle-stage near-optimal share to jump from $57.53\%$ to $83.80\%$ (Table~15). Hence, the fairness consequences of universal rules such as bench capacity depend on each set's specific trait-graph structure and must be simulated case by case on candidate releases.

Second, the marginal utility of resource slots bifurcates: power gains decay rapidly while transition flexibility continues to expand. Expanding the bench from 1 to 6 slots increases the 400-gold bench pivot share from $25.07\%$ to $74.05\%$ (Tables~6--8), yet adds only 0.54 cumulative points to middle-stage mean power (with 6-slot full-bench occupancy at just $37.00\%$). This demonstrates that the primary design value of larger bench capacities is not lifting numerical power ceilings, but providing a buffer, error-tolerant, for flexible mid- and late-game pivoting.

Third, community player reception is driven by ``clear, concentrated endgame archetypes'' and ``low-lock-in transitional pathways,'' rather than mechanical late-game numerical parity. Across regressions on 147,240 ratings spanning 12 sets, neither late-stage near-optimal share nor maximum dominance significantly affects reception. Bottom-rated S10 (3.09) actually has a higher late-stage near-optimal share ($77.77\%$) than top-rated S6 (9.70, $56.39\%$). The metrics that significantly explain reception are the two negative predictors: effective trait profiles ($t = -2.423, p = 0.036$) and opening--endgame mutual information ($t = -2.331, p = 0.042$. Table~12). S6 features concise effective profiles (65.12), low opening lock-in (1.59 nats), and five mainstream compositions alternating leadership along the budget axis ($11.30\%$--$29.22\%$ each). S10 exhibits high endgame fragmentation (222.99), rigid paths (2.32 nats), and a single 3 EDM archetype monopolizing $65.18\%$ of the budget leadership span (Figure~20). Players evidently prefer a dynamic problem-solving experience combining a handful of legible endgame targets with smooth entry paths from diverse openings.

\subsection{Strategic Advantages and Limitation}

Three strategic advantages are offered to game company by this framework compared with costly, lagging internal manual playtesting and black-box deep reinforcement learning simulations that break whenever a set rotates. (1) Zero-data pre-release intervention: using only static numerical tables and shop odds, ecological previews are enabled prior to client implementation. (2) Strong cross-set transferability: under whole-set-family holdout tests, $80.66\%$ pairwise ranking accuracy is achieved using generalizable attributes and active traits, with non-transferable unit-ID embeddings discarded (Table~11). (3) Causal interpretability: via budget-axis growth curves, ``overtuned stats'' are distinguished from ``underpriced assembly,'' and hub transitional units are pinpointed via paired exclusion (such as a 30.21 percentage-point swing in 3 Lagoon attainment in S7.5 driven by a single unit, Figure~18).

At the same time, four scope boundaries must be recognized by design teams applying this framework. (1) An independent infinite unit pool is assumed by the model, and endogenous rolling-cost increases caused by multi-player contention for popular units are omitted. (2) A one-step greedy return-per-gold policy is followed by the simulated agent, while win/loss-streak interest economies and multi-step full-board pivots under low player health are not yet modeled. (3) Nonlinear interactions involving item crafting, board positioning, and intricate spell mechanics cannot be exhausted by static attributes, which causes cross-set transfer accuracy on closely matched pairs (same population, copy cost within $10\%$) to drop to $57.63\%$ (Table~11). (4) Non-numerical factors such as art themes or set-specific mechanics cannot be isolated by the community rating regressions, which rely on 12 sets. For example, S10's expected score still exceeds the observed rating by 3.78 points, although it is correctly lowered by leave-one-set-out forecasting (Table~17).

\subsection{Deployment of System Evaluation and Forecasting}

Leveraging its strengths while respecting its boundaries, game company can embed this framework as a pre-release quantitative screening engine within set iteration workflows:

\paragraph{Zero-data health checks at the spreadsheet stage}: Prior to opening public test servers, scan early-, mid-, and late-stage competitiveness and lead persistence along a common budget axis (e.g., prioritizing early snowball inspection in S9.5 and late-stage scaling in S3). For dominant traits, directly compare growth-curve shifts under ``nerfing top-tier rewards'' versus ``raising key unit costs or reassigning transitional unit traits,'' and run paired exclusion tests to detect single-bridge bottlenecks that choke archetype assembly.
\paragraph{Confidence-guided playtesting resource allocation}: For lopsided lineup matchups separated with high model confidence (the $80.66\%$ accuracy regime), rectify overt numerical imbalances from model outputs. Concentrate expensive manual QA and internal playtesting on the gray zone of equal-population, near-equal-cost matchups (the $57.63\%$ regime) to empirically stress-test items, positioning, and spell interactions.
\paragraph{Pre-release reception risk warning and closed-loop calibration}: Feed a candidate set's effective trait profiles and mutual information into the historically calibrated logit model for early reception screening. Whenever red-flag signals appear, prune redundant minor traits and strengthen cross-archetype transitional connectivity before launch. Such signals include endgame fragmentation, strong opening lock-in, or single-archetype dominance across the budget axis. Post-launch, continuously recalibrate parameters using live telemetry logs to establish an enduring closed loop from set-level risk alerts to player retention attribution.

\subsection{Conclusion}
This paper develops a designer-oriented system balance evaluation framework for auto battlers, overcoming the MOBA-centric and player-centric limitations of esports analytics and extending the tradition of statistical modeling for competitive rule design in sports management. Our findings demonstrate that ``flexible, low-lock-in transitional pathways'' combined with ``clear, concise endgame archetypes'' are core structural features driving high player evaluations, and that auto battler balance is jointly governed by transition freedom under stochastic shop draws and dynamic competition at matched budgets. The proposed framework empowers game development teams, while sets remain at the static numerical table stage, to anticipate reception risks, triage live playtesting, and diagnose imbalance hotspots, advancing game balance design from experiential trial-and-error toward interpretable, predictive quantitative systems engineering.

\section{Declaration}
The authors used Codex to help draft and revise the manuscript, check the English translation, and compare reported values with simulation results. The author also used Codex to help write and debug code for the simulations, statistical analyses, tables, and figures. The author reviewed and revised the manuscript by themselves.

The paper has no competing interest and related funding.

\section{Contributions}
\textbf{Yizhou Cai}. Conceptualization, Methodology, Software, Validation, Formal analysis, Investigation, Data curation, Visualization, Writing – original draft, Writing – review \& editing.

\noindent \textbf{Jiahong Sun}. Writing – original draft, Writing – review \& editing.

\bibliographystyle{chicago}
\bibliography{references}
\end{document}